\documentclass[]{amsart}

\usepackage{stmaryrd,comment}
\usepackage{braket}
\usepackage{mathtools}
\usepackage{enumerate}
\usepackage{booktabs}
\usepackage{rotating}
\usepackage{amssymb}

\newtheorem{thm}{Theorem}[section]
\newtheorem{prop}[thm]{Proposition}
\newtheorem{lemma}[thm]{Lemma}
\newtheorem{cor}[thm]{Corollary}
\theoremstyle{definition}
\newtheorem{defin}[thm]{Definition}

\renewcommand\P{{\mathcal P}}

\renewcommand\phi\varphi 
\newcommand\dep{\mathtt{D}}
\newcommand\con{\mathtt{C}}
\newcommand\emp{\ibot}

\renewcommand\iff{\quad\text{iff}\quad}

\newcommand\dup{\mathsf U}

\newcommand\ft{\mathsf{ft}}

\newcommand\Flat{\mathsf{Flat}}
\newcommand\iffteam{\mathrel{\equiv}}

\newcommand\La{\mathcal L}

\makeatletter
\newcommand{\iland}{\mathrel{\vphantom{\land}\mathpalette\iland@\relax}}
\newcommand{\ilor}{\mathrel{\vphantom{\lor}\mathpalette\ilor@\relax}}
\newcommand{\ilnot}{\mathord{\vphantom{\lnot}\mathpalette\ilnot@\relax}}
\newcommand{\ibot}{\mathord{\vphantom{\bot}\mathpalette\ibot@\relax}}
\newcommand{\itop}{\mathord{\vphantom{\top}\mathpalette\itop@\relax}}
\newcommand{\iland@}[2]{\ooalign{\raisebox{.15ex}{\rotatebox[origin=c]{-90}{$\m@th#1\leqslant$}}}}
\newcommand{\ilor@}[2]{\ooalign{\raisebox{.15ex}{\rotatebox[origin=c]{-90}{$\m@th#1\geqslant$}}}}
\newcommand{\ibot@}[2]{\ooalign{$\m@th#1\bot$\cr\kern.2em$\m@th#1\bot$}}
\newcommand{\itop@}[2]{\ooalign{$\m@th#1\top$\cr\kern.2em$\m@th#1\top$}}
\newcommand{\ilnot@}[2]{\ooalign{\raisebox{.2ex}{$\m@th#1\neg$}\cr\raisebox{-.2ex}{$\m@th#1\neg$}}}
\makeatother

\newcommand\ekv\leftrightarrow

\newcommand{\slnot}{\mathord{{\sim}}}

\newcommand\dom{\mathop\mathrm{con}}
\newcommand\FV{\mathop\mathrm{fv}}

\newcommand\M{\mathcal M}

\title{Quantified Logic of Team Properties}
\author{Fredrik Engstr\"om}
\address{Department of Philosophy, Linguistics and Theory
of Science,\newline University of Gothenburg, Sweden}
\email{fredrik.engstrom@gu.se}
\thanks{Corresponding author: Fredrik Engstr\"om.}
\date{\today}

\begin{document}

\begin{abstract}
In Quantified Logic of Team Properties (QLTP) a predicate denotes
a family of relations. We show that uniform substitution preserves
consequence. Requiring each predicate to denote the powerset of
a relation gives Team Logic with lax semantics. We give a normal
form for QLTP in which quantification over supplements of a team
precedes quantification over individuals. We use it to relate
Kontinen and Yang's logic FOT, Independence Logic and Team Logic
and to determine when the possibility operator can replace split
disjunction. Finally, we characterize the consequences of Team
Logic preserved under all uniform substitutions, allowing fresh
predicate symbols. Over finite structures this schematic fragment
coincides with QLTP. Over arbitrary structures it strictly contains
QLTP, already for sentences with a single unary predicate.
\end{abstract} 

\maketitle

\section{Introduction}

Dependence Logic, introduced by Väänänen~\cite{Vaeaenaenen2007}, extends
first-order logic by allowing one to express functional dependence between
variables. Its defining semantic framework is team semantics, originally
introduced by Hodges in his seminal work on compositional semantics for
IF-logic \cite{Hodges1997}. In team semantics, formulas are evaluated not
with respect to a single assignment, but with respect to a team, that is, a
set of assignments. Hodges’s insight provided a uniform, compositional
account of the semantics underlying IF-logic, and later became the foundation
for Dependence Logic and a wide range of related formalisms.

Several other extensions of first-order logic based on team semantics have
since been introduced, including Independence
Logic~\cite{GradelVaananen2013Independence} and Inclusion
Logic~\cite{galliani2012inclusion}. Like Dependence Logic, these are obtained
by adding new atomic formulas to first-order logic. At the level of
sentences, all three logics are strictly more expressive than first-order
logic and are contained in existential second-order
logic~\cite{Vaeaenaenen2007,galliani2012inclusion}.

In these logics ordinary predicates are interpreted pointwise. Given a tuple
$\bar x$ of distinct variables, we may identify a team on these variables
with the relation consisting of the tuples of values assigned to $\bar x$ by
the assignments in the team. In an ordinary structure $\mathcal N$, the atom
$P(\bar x)$ holds on a team iff the corresponding relation is a subset of
$P^{\mathcal N}$. Thus $P(\bar x)$ defines the family of relations
$\P(P^{\mathcal N})$. An arbitrary formula with the same free variables need
not define a family of this form. This is why substituting a formula for a
predicate need not preserve consequence.

For example, writing $\ilor$ for split disjunction, we have in
Dependence Logic
\[
  \forall x\,(P(x)\ilor P(x))\models\forall x\,P(x),
\]
since the union of two teams satisfying $P(x)$ also satisfies
$P(x)$.
If we replace $P(x)$ by the constancy atom $\con(x)$, the
entailment fails. Indeed, on a two-element domain the team
obtained by universally quantifying $x$ can be split into
two singleton teams, on each of which $x$ is constant,
although it takes two distinct values on their union.
For the corresponding example in propositional Dependence
Logic see \cite{Yang2016}.

In the propositional setting this problem was addressed in
\cite{EngstromLorimer2023}, where the Logic of Team Properties (LTP) was
 introduced. Given a Boolean algebra $B$, its powerset $\P(B)$ is taken as
 the algebra of semantic values. Since propositional variables are allowed to take arbitrary
values in $\P(B)$, the resulting logic is closed under uniform
substitutions.

The aim of the present paper is to extend this line of thought to the
first-order level. We introduce QLTP, a quantified logic of team properties
in which uniform substitution preserves consequence. 
In the first-order setting, however, quantification relates
properties of teams defined on different sets of variables.
This makes it less straightforward to extend the algebraic
construction used for LTP. We therefore give a direct
semantic definition of QLTP.

We allow each $k$-ary predicate to denote an arbitrary family of $k$-ary
relations. A formula whose free variables are among $x_1,\ldots,x_k$ defines
just such a family. Substituting the formula for a predicate therefore
amounts to reinterpreting the predicate by the family defined by the
formula.

The usual pointwise interpretation of predicates can be recovered in two ways.
If each predicate is required to denote the powerset of a relation, we obtain
a presentation of Team Logic
\cite{Vaananen2007TeamLogic,Lueck2018Axiomatizations}, an extension of
 Dependence Logic by contradictory negation. By
 Proposition~\ref{prop:flat-substitution}, a substitution preserves sentence
 validity in Team Logic iff each formula substituted is \emph{flat in Team
 Logic}, that is, in every ordinary structure it holds on a team iff it holds
 on every singleton subteam.
For closure under flat substitutions in the propositional
setting, see \cite{IemhoffYang2016}.

Alternatively, we may allow predicates to denote arbitrary families of
relations and express in QLTP that a predicate atom holds on every singleton
subteam. This observation allows us to interpret Dependence Logic,
Independence Logic, Kontinen and Yang's logic FOT and inquisitive team logic
in QLTP without imposing any restrictions on the interpretation of the
predicates. The resulting translations preserve the consequence relation. 

The comparison with second-order logic in Section~\ref{sec:second-order} leads
to a normal form for QLTP (Theorem~\ref{thm:two-prefixes}). In this normal
form a quantifier-free matrix is preceded by two blocks of quantifiers, the
first ranging over supplements of the team and the second over individual
elements of the domain. Variables quantified in the second block thus have
constant values throughout the team. Split disjunction is used only
to express that a tuple occurs in the team or that a predicate holds
on the empty team. In particular, every Team Logic formula is equivalent
to one in which the possibility operator replaces split disjunction
(Corollary~\ref{cor:possibility}). Nevertheless, split disjunction
is not uniformly definable in this smaller language.

For nonempty teams over ordinary structures, the normal form gives a simple
description of the relationship between FOT, Independence Logic and Team
Logic. FOT defines precisely the elementary team properties. Prefixing the
translations of FOT formulas by existential quantifiers over supplements
gives the expressive power of Independence Logic. Allowing universal
quantifiers over supplements as well gives the expressive power of Team
Logic (Corollary~\ref{cor:eso-prefix}).

Finally, we consider the \emph{schematic fragment} of Team
Logic, consisting of those consequences of Team Logic that
are preserved under every uniform substitution. Allowing fresh
predicate symbols in substitutions, we show that over finite
structures the schematic fragment of Team Logic coincides with
QLTP. Over arbitrary structures the inclusion is strict.
Indeed, there is a sentence with a single unary predicate
which is schematically valid in Team Logic but has a QLTP
countermodel of every infinite cardinality
(Theorem~\ref{thm:schematic}).

\section{Quantified Logic of Team Properties}

For a relational signature $\La$, possibly with individual
constants, the formulas of QLTP are given by
\begin{equation*} 
\varphi ::= 
P(\bar t) \mathrel| t=t' \mathrel| \con(t) \mathrel| \emp \mathrel|  \lnot \varphi \mathrel| 
\varphi \land \varphi \mathrel| \varphi \ilor \varphi \mathrel|
\exists x \, \varphi.
\end{equation*}

Here $P$ is a $k$-ary predicate symbol of $\La$, $\bar t$ is a
$k$-tuple of terms and each term is a variable or a constant symbol.
We allow $k=0$.\footnote{Most of the results in this paper seem to extend
to signatures with function symbols. For simplicity, we
restrict attention to relational signatures.}

The atom $\con(t)$ expresses that the term $t$ is constant, and
the empty-team constant $\emp$ holds exactly on the empty team.
We write $\lnot$ for contradictory negation, $\land$ for conjunction
and $\ilor$ for the split disjunction of Dependence Logic.

We call the structures in which we interpret QLTP \emph{team
property structures}, or \emph{property structures} for short.

\begin{defin}\label{structure} 
A \emph{team property structure} $\M$ for $\La$ consists of a nonempty domain $M$
together with an interpretation $I$ of the symbols in the signature $\mathcal
L$ such that $I(c) \in M$ for each constant symbol $c$, and
$I(P) \subseteq \mathcal P(M^k)$ for each $k$-ary predicate symbol $P$.
\end{defin}
Fix a property structure $\M=(M,I)$. A \emph{context} is a
finite set $V$ of variables. A team in context $V$ is a set
$X\subseteq M^V$ of assignments. We write $\dom(X)=V$, taking
the context to be specified also when $X=\emptyset$. We may
also denote a context by a tuple enumerating it. For $U\subseteq V$
we write $X(U)$ for the set of restrictions of assignments
in $X$ to $U$.

For a tuple of terms $\bar t=\langle t_1,\ldots,t_k\rangle$
with variables in $V$, put
\[
  X(\bar t)=\{\langle t_1^s,\ldots,t_k^s\rangle:s\in X\}
       \subseteq M^k,
\]
where $t^s$ is the value of the term $t$ under the assignment $s$.
Thus, for an enumeration $\bar v$ of $V$ we may identify
$X$ with the relation $X(\bar v)$. In particular $M^0=\{\emptyset\}$,
and for the empty tuple the relation is $\{\emptyset\}$ if $X$ is
nonempty and $\emptyset$ otherwise.

For $F:X\to\P(M)\setminus\{\emptyset\}$, the
\emph{supplement} of $X$ by $F$ at $x$ is
\[
  X[F/x]=\{s[a/x]:s\in X,\ a\in F(s)\}.
\]
Here $s[a/x]$ assigns $a$ to $x$ and otherwise agrees with $s$.
The context of $X[F/x]$ is $\dom(X)\cup\{x\}$, also when
$X=\emptyset$.
We write $X[M/x]$ and $X[a/x]$ when $F$ has the constant value
$M$ and $\{a\}$, respectively.%

\begin{defin}\label{satdefteam}
The satisfaction relation $\M ,X \models  \varphi$, where
$\FV(\varphi) \subseteq \dom(X)$, is defined as follows.
\begin{enumerate}
\item $ \M ,X \models P(\bar t) \text{ iff } X(\bar t) \in I(P)$.
\item $ \M ,X \models t=t' \text{ iff } \forall s \in X, t^s=t'^s$.
\item $ \M ,X \models \con(t) \text{ iff } |X(t)| \leq 1$.
\item $ \M ,X \models \emp \text{ iff } X = \emptyset$.
\item $\M,X \models \lnot \varphi \text{ iff } \M,X \not\models \varphi$.
\item $\M ,X \models  \varphi \land \psi \text{ iff } \M ,X \models \varphi \text{ and } \M 
	,X \models  \psi$.
\item $\M,X\models\varphi\ilor\psi$ iff $\exists Y\cup Z=X$,
$\M,Y\models\varphi$ and $\M,Z\models\psi$.
\item $\M,X\models\exists x\,\varphi$ iff $\exists F:X\to\P(M)\setminus\{\emptyset\}, \M,X[F/x]\models\varphi$.
\end{enumerate}
\end{defin}

For a fixed signature $\La$ and a finite context $V$, a
\emph{team property} is a class $\mathcal K$ of pairs $(\M,X)$,
where $\M$ is a property structure for $\La$ and $X$ is a team
in context $V$ over $\M$. We say that $\mathcal K$ is
\emph{definable} in QLTP if there is a formula $\varphi$ with
$\FV(\varphi)\subseteq V$ such that
\[
  (\M,X)\in\mathcal K \iff \M,X\models\varphi.
\]
When $\M$ is fixed, we identify a team property with the
corresponding set of teams.

For a sentence $\varphi$, we write $\M \models \varphi$ if
$\M,\{\emptyset\} \models \varphi$, where $\{\emptyset\}$ is the
singleton team consisting of the empty assignment. For a set $\Gamma$
of sentences, we write $\Gamma \models \varphi$ if every property
structure satisfying all sentences in $\Gamma$ also satisfies $\varphi$.

For formulas in a common finite context we also consider
consequence on teams. In this case the premises and conclusion
are evaluated on the same team, which may be empty.
The two notions of consequence need not coincide even for
sentences. For example, $\lnot\ibot$ is a valid sentence
but fails on the empty team.

We first verify that satisfaction depends only on the values of
the free variables.

\begin{prop}If $X(\FV(\varphi))=Y(\FV(\varphi))$ then 
$\M,X \models \varphi$ iff $\M,Y \models \varphi$.
\end{prop}
\begin{proof}
We argue by induction on $\varphi$, writing $V=\FV(\varphi)$.
The atomic and Boolean cases are immediate. For $\ilor$, any split of
$X$ gives a split of $Y$ with the same projections onto $V$: place each
assignment of $Y$ in every part where its restriction to $V$ occurs.
For $\varphi=\exists x\,\psi$, give each assignment of $Y$ all the
$x$-values chosen for assignments of $X$ agreeing with it on $V$.
The supplemented teams then agree on $V\cup\{x\}$. In both cases the
claim follows by the induction hypothesis and symmetry.
\end{proof}

Locality explains why we omit the split conjunction
$\iland$ of \cite{EngstromLorimer2023}. Its semantic clause requires
$X=Y\cap Z$ for two teams in the same context as $X$ satisfying the
respective arguments. The difficulty is that projection need not
preserve intersections.

Let $M=\{0,1\}$ and $I(P)=\{M\}$, so that a team satisfies $P(x)$
exactly when both $0$ and $1$ occur as values of $x$. In the context
$\{x,y\}$, write assignments as ordered pairs and take
\[
  Y=\{\langle 0,0\rangle ,\langle 1,0\rangle \}, \qquad Z=\{\langle 0,0\rangle ,\langle 1,1\rangle \}.
\] 
Both teams satisfy $P(x)$, so their intersection $X=\{\langle 0,0\rangle \}$
satisfies $P(x)\iland P(x)$. Now restrict $X$ to $\{x\}$. In this context the
only team satisfying $P(x)$ is the full unary team, whose intersection with
itself is again the full team. Thus $X(\{x\})$ fails
$P(x)\iland P(x)$, although it has exactly the same
$x$-values as $X$.

For the same reason we omit the internal negation $\ilnot$
of \cite{EngstromLorimer2023}, since it would make split
conjunction definable by
$\ilnot(\ilnot\varphi\ilor\ilnot\psi)$.

We next show that uniform substitution of formulas for predicate symbols preserves entailment in QLTP.

\begin{prop}\label{prop:substitution}
For each $k$-ary predicate symbol $P$ of $\La$, let $\bar x_P$
be a tuple of $k$ distinct variables and let $\psi_P$ be a
formula with free variables among $\bar x_P$. We allow fresh
predicate symbols in a common extension of $\La$.

Let $\sigma$ be the simultaneous substitution replacing each
$P(\bar t)$ by $\psi_P[\bar t/\bar x_P]$, after first renaming
any bound variables of $\psi_P$ occurring in $\bar t$ to fresh
variables. Then
\[
  \Gamma\models\varphi
  \quad\Longrightarrow\quad
  \sigma(\Gamma)\models\sigma(\varphi),
\]
both for sentence consequence and for consequence on teams
in a common finite context.
\end{prop}
\begin{proof}
Given a property structure $\M=(M,I)$ for the extended signature,
let $\M_\sigma=(M,I_\sigma)$ agree with $\M$ on individual
constants and put
\[
  I_\sigma(P)=\{X(\bar x_P)\mid X \text{ is a team in context }
                  \bar x_P \text{ and } \M,X\models\psi_P\}.
\]
For an atom $P(\bar t)$, let $f(s)$ assign to each variable
in $\bar x_P$ the value under $s$ of the corresponding term
in $\bar t$. Taking the bound variables of $\psi_P$ fresh
for both $\dom(X)$ and $\bar x_P$, we obtain by induction
on $\psi_P$, as in the proof of locality, extending $f$ by
the identity on freshly quantified variables,
\[
  \M,X\models\psi_P[\bar t/\bar x_P]
  \iff \M,f[X]\models\psi_P
  \iff \M_\sigma,X\models P(\bar t).
\]
For the first equivalence, splits are carried over by taking
images and, in the other direction, inverse images. A
supplementing function $F$ on $X$ induces the function
\[
  G(s')=\bigcup_{\substack{s\in X\\f(s)=s'}}F(s)
\]
on $f[X]$. Conversely, a supplementing function $G$ on
$f[X]$ gives the function $G\circ f$ on $X$.
The second equivalence follows from the definition of
$I_\sigma(P)$, since $f[X](\bar x_P)=X(\bar t)$.
By induction on $\theta$ we now obtain, for every team $X$
whose context contains $\FV(\theta)$,
\begin{equation}\tag{SUB}\label{eq:substitution}
  \M,X\models\sigma(\theta)
  \iff \M_\sigma,X\models\theta.
\end{equation}
Applying this equivalence to the premises and conclusion
proves both assertions.
\end{proof}

\subsection{Universal quantification and adjunctions}
\label{sec:universal-adjunctions}

Using contradictory negation, we define universal quantification by
\[
\forall x\,\varphi := \lnot\exists x\,\lnot\varphi.
\]
Its semantic clause is therefore
\[
\M,X\models\forall x\,\varphi \iff \M,X[F/x]\models\varphi \text{ for every }
F:X\to\mathcal P(M)\setminus\{\emptyset\}.
\] 
Thus universal quantification requires truth under every supplementation of
the team, not only under $X[M/x]$, as in Dependence Logic.

For example, if $M=\{0,1\}$ and $I(P)=\{M\}$, then the
full expansion of $\{\emptyset\}$ satisfies $P(x)$, whereas
$\M\not\models\forall x\,P(x)$, since the supplement assigning
only $0$ to $x$ fails to satisfy $P(x)$.

To explain this choice, fix a property structure with domain
$M$, a finite context $V$ and a variable $x\notin V$.
Write $\mathcal T_V=\mathcal P(M^V)$ for the set of teams
in context $V$. Projection is the map
\[
\pi_x:\mathcal T_{V\cup\{x\}}\to\mathcal T_V,
\qquad
\pi_x(Y)=\{s\upharpoonright V:s\in Y\}.
\]
The teams $Y$ with $\pi_x(Y)=X$ are exactly the supplements $X[F/x]$
of $X$. 

For a team property $B\subseteq\mathcal T_V$, define its \emph{weakening} by
\[
W_x(B)=\{Y\in\mathcal T_{V\cup\{x\}}:\pi_x(Y)\in B\}.
\]
By locality, this is how a formula whose free variables are contained in $V$ is interpreted in the larger context
$V\cup\{x\}$.

For $A\subseteq\mathcal T_{V\cup\{x\}}$, define
\[
\begin{aligned}
\exists_x A
  &=\{\pi_x(Y):Y\in A\},\\
\forall_x A
  &=\{X\in\mathcal T_V:
       \text{every }Y\text{ with }\pi_x(Y)=X
       \text{ belongs to }A\}.
\end{aligned}
\]
These operations interpret the existential and universal quantifiers.

\begin{prop}
\label{prop:adjoints}
For $A\subseteq\mathcal T_{V\cup\{x\}}$ and
$B\subseteq\mathcal T_V$,
\begin{align*}
\exists_x A\subseteq B &\iff A\subseteq W_x(B), \text{ and} \\
W_x(B)\subseteq A &\iff B\subseteq\forall_x A.
\end{align*}
\end{prop}
\begin{proof}
Both sides of the first equivalence say that $\pi_x(Y)\in B$ whenever
$Y\in A$. Both sides of the second say that $Y\in A$ whenever
$\pi_x(Y)\in B$.
\end{proof}
These equivalences are called \emph{adjunctions}, written
\[
\exists_x\dashv W_x\dashv\forall_x.
\] 
They say that $\exists_x A$ is the least property $B$ whose weakening contains
$A$, whereas $\forall_x A$ is the greatest property $B$ whose weakening is
contained in $A$. In terms of consequence on teams, $\exists x\,\varphi$ is
the strongest $x$-free consequence of $\varphi$, and $\forall x\,\varphi$ is
the weakest $x$-free sufficient condition for $\varphi$. These requirements
uniquely determine both quantifier operations from weakening.

The full expansion $X[M/x]$ is itself a supplement of $X$ and contains
every other supplement. Hence, if the property defined by $\varphi$ is
downward closed, that is, preserved under taking subteams, then
\[
  \M,X\models\forall x\,\varphi
  \iff \M,X[M/x]\models\varphi.
\]
This recovers the usual universal quantifier of Dependence Logic.
For the corresponding adjunctions on downward closed team
properties see Abramsky and V\"a\"an\"anen~\cite{Abramsky2009}.
Here both adjoints to weakening are defined on arbitrary team
properties.

\subsubsection*{The propositional fragment}

We can now make the connection with LTP precise. Let $B$ be
a Boolean algebra with join $+$, meet $\cdot$ and complement
$-$. Consider the fragment of LTP given by $\ibot,\lnot,\land$
and $\ilor$. Propositional variables denote arbitrary subsets
of $B$, $\ibot$ denotes $\{0\}$, $\lnot$ and $\land$ are
interpreted by complementation and intersection in $\P(B)$,
and
\[
  A\ilor C=\{a+c:a\in A,\ c\in C\}.
\]
As in \cite{EngstromLorimer2023}, we write
$\Gamma\models_B\varphi$ if, for every valuation, each
element of $B$ satisfying all formulas in $\Gamma$ also
satisfies $\varphi$.

Fix a domain $M$ and a context $V$ enumerated by $\bar x$.
Put $B=\mathcal T_V=\P(M^V)$ and replace each $p_i$ by
$P_i(\bar x)$, where the $P_i$ are distinct predicates of
arity $|V|$. Under this translation $\models_B$ coincides
with consequence on teams over $M$. Indeed, each $P_i(\bar x)$
may denote any family of teams in context $V$, and the join
of two teams is their union. By the proof of locality,
weakening preserves all four operations.

In the empty context we obtain the two-element Boolean
algebra $\mathbf 2$ for every $M$. Its elements are
$\emptyset$ and $\{\emptyset\}$, so a nullary predicate
has four possible semantic values. For sentence consequence
we consider only $\{\emptyset\}$, which amounts to adding
the premise $\lnot\ibot$ in LTP over $\mathbf 2$.

If $|M|=1$, we obtain $\mathbf 2$ in every context and all
of QLTP reduces to this propositional fragment. Replace each
$P(\bar t)$ by $p_P$, equality and constancy atoms by truth,
and delete all quantifiers. Indeed, there is only one
assignment in each context and a supplement is empty iff
the original team is empty. In particular,
$p\ilor p\models_{\mathbf 2}p$, since the union of two
teams is one of them. Compare the example in the introduction.

\subsection{An Ehrenfeucht--Fra\"iss\'e game}
\label{sec:ef-game}

The semantic clauses for split disjunction and existential
quantification give rise to an Ehrenfeucht--Fra\"iss\'e game
for QLTP with two kinds of moves, splitting and supplementation.
For similar games for Team Logic and Inclusion Logic, see
\cite{Vaananen2007TeamLogic} and \cite{GallianiHella2013},
respectively. 
In both of these games there is also a duplication move
corresponding to full team expansion. In QLTP universal
quantification is dual to existential quantification, and
full team expansion is definable by
Proposition~\ref{prop:duplication}. Thus no separate
duplication move is needed.

We show that, in a fixed finite signature and
context, a team property is definable in QLTP iff there is
an $r$ such that Player I can win the $r$-round game whenever
the two teams disagree on the property.

Fix a finite relational signature $\La$, possibly with constants, and
a finite context $V$. The game starts with two property
structures $\M,\mathcal N$ and teams $X,Y$ in context $V$. Player II
loses if the teams disagree on an atom in the current context. 
The atoms are $P(\bar t)$, $t=u$, $\con(t)$
and $\ibot$. In each round Player I chooses one of the two teams.
We describe the moves when $X$ is chosen; the other case is symmetric.

\begin{itemize}
\item \emph{Split.} Player I chooses a cover $X=X_0\cup X_1$, and
Player II answers with a cover $Y=Y_0\cup Y_1$. Player I then chooses
$i\in\{0,1\}$, and play continues with $X_i,Y_i$.

\item \emph{Supplement.} For a fresh variable $z$, Player I chooses
a team $X'$ in the enlarged context with $\pi_z(X')=X$. Player II
answers with a team $Y'$ with $\pi_z(Y')=Y$, and play continues with
$X',Y'$. 
\end{itemize}

Write $(\M,X)\simeq_r(\mathcal N,Y)$ if Player II can maintain atomic
agreement for $r$ rounds. The \emph{rank} of a formula is the greatest
nesting depth of $\ilor$ and $\exists$ after expanding abbreviations.
Atoms have rank zero, and Boolean connectives do not increase
rank. Bound variables may always be renamed to be fresh.

\begin{thm}\label{thm:ef-definability} 
$(\M,X)\simeq_r(\mathcal N,Y)$ iff the two teams agree on every QLTP formula
of rank at most $r$ with free variables in $V$. Consequently, a property of
teams in context $V$ is definable in QLTP iff it is a union of
$\simeq_r$-classes for some $r$.
\end{thm}

\begin{proof}
We show by induction on $\varphi$ that, for every $r$ at least
the rank of $\varphi$, any two $\simeq_r$-equivalent pairs
agree on $\varphi$. The atomic and Boolean
cases are immediate. For $\varphi=\psi\ilor\theta$, Player I
may choose a split witnessing that one of the teams satisfies
$\varphi$. Since Player I may then choose either part,
Player II must answer with a split for which both corresponding
pairs of teams are $\simeq_{r-1}$-equivalent. The claim follows
by the induction hypothesis. The case of $\exists x\,\psi$
is similar, using the supplement move.

For the converse, we show by induction on $r$ that
in each finite context there are only finitely many $\simeq_r$-classes
and that each has a defining formula of rank at most $r$. At rank
zero we record which atoms hold and which fail. There are only
finitely many atoms in the given signature and context.

Suppose that each $\simeq_r$-class $p$ has a defining formula
$\chi_p$ of rank at most $r$. By renaming we may use the same
fresh variable $z$ for every supplement move from the given
context. Consider the formulas
\[
  \chi_p\ilor\chi_q
  \qquad\text{and}\qquad
  \exists z\,\chi_s,
\]
where $p,q$ range over the $\simeq_r$-classes in context $V$
and $s$ over those in context $V\cup\{z\}$.

Agreement on all formulas of the first form means that every
split of either team can be matched by a split of the other
team whose corresponding parts are $\simeq_r$-equivalent.
Similarly, agreement on all formulas of the second form means
that every supplement of either team can be matched by a
$\simeq_r$-equivalent supplement of the other. Thus Player II
has a winning strategy for $r+1$ rounds iff the teams agree
on all these formulas and on the atoms in context $V$.

Since there are only finitely many such formulas, there are
only finitely many $\simeq_{r+1}$-classes. Each class is defined
by the conjunction of the formulas that hold in the class
and the negations of those that do not. This formula has
rank at most $r+1$, completing the induction.

The last assertion follows by taking the Boolean disjunction
of the defining formulas of the classes in question, using
$\ibot\land\lnot\ibot$ for the empty union.
\end{proof}

We end this section with an observation valid for arbitrary
signatures. Associate with each predicate symbol $P$ a
propositional variable $p_P$. After expanding abbreviations,
form $\varepsilon(\varphi)$ by replacing each $P(\bar t)$
by $p_P$, all other atoms by truth and $\ilor$ by $\land$,
and deleting all quantifiers.

\begin{lemma}\label{lem:empty-team}
Let $\M=(M,I)$ and let $v_\M(p_P)=1$ iff $\emptyset\in I(P)$.
Then
\[
  \M,\emptyset\models\varphi
  \iff v_\M\models\varepsilon(\varphi).
\]
\end{lemma}
\begin{proof}
This follows by induction, since the only split of the empty
team is into two empty teams and its only supplement is empty.
\end{proof}

Thus two empty teams in the same context agree on all formulas
iff they agree on those of rank at most one. Indeed, for a
fresh $z$, $\exists z\,P(z,\ldots,z)$ tells us whether
$\emptyset\in I(P)$.

\section{Interpreting team logics in QLTP}

In Dependence Logic, Independence Logic, FOT and inquisitive team logic,
ordinary predicate atoms are evaluated pointwise on a team. We show how to
recover this reading in QLTP and how to express the atoms and operations used
by these logics, including dependence, inclusion, independence and full team
expansion. We then use these definitions to give translations into QLTP that
preserve consequence in both directions.  

\subsection{Definable constants and operators}\label{sec:operators}

Fix a property structure $\M$ and write $X\models\varphi$ for
$\M,X\models\varphi$. We begin with the constants for truth and falsity,
Boolean disjunction $\lor$ and material implication $\to$.
We call $\lnot,\land,\lor$ and $\to$ the \emph{Boolean connectives},
since their usual truth tables apply to the team as a whole.
In particular, we distinguish Boolean disjunction $\lor$ from split
disjunction $\ilor$. We also define upward closure, subteam implication
and subteam negation. These last three operations are evaluated by
considering the subteams of $X$.

\begin{center}
\begin{tabular}{@{}l@{\qquad}p{0.53\linewidth}@{}}
\toprule
Definition & Truth condition \\
\midrule
$\top := \lnot(\ibot\land\lnot\ibot)$
  & always true \\
$\bot := \lnot\top$
  & always false \\
\addlinespace
$\varphi\lor\psi := \lnot(\lnot\varphi\land\lnot\psi)$
  & $X\models\varphi$ or $X\models\psi$ \\
$\varphi\to\psi := \lnot(\varphi\land\lnot\psi)$
  & if $X\models\varphi$, then $X\models\psi$ \\
\addlinespace
$\uparrow\varphi := \varphi\ilor\top$
  & some $Y\subseteq X$ satisfies $\varphi$ \\
$\varphi\subset\psi := \lnot\uparrow(\varphi\land\lnot\psi)$
  & every $Y\subseteq X$ satisfying $\varphi$ also satisfies $\psi$ \\
$\slnot\varphi := \varphi\subset\ibot$
  & no nonempty $Y\subseteq X$ satisfies $\varphi$ \\
\bottomrule
\end{tabular}
\end{center}
The constant $\bot$ is false on every team, whereas $\ibot$
holds exactly on the empty team. To see why $\ibot$ is needed,
take a one-element domain and put $I(P)=\P(M^k)$ for every
$k$-ary predicate $P$. All other atoms then hold on every team.
Since every team admits a split and a supplement, it follows
by induction that no formula omitting $\ibot$ can distinguish
the empty team from a nonempty team in the same context.

We next define the dependence atom and the two \emph{constant
quantifiers}. For dependence we use the definition of Abramsky
and V\"a\"an\"anen~\cite{Abramsky2009}. For constant existential
quantification compare
\cite{KontinenYang2023Elementary}.
Here $\bar x=\langle x_1,\ldots,x_k\rangle$ and the empty
conjunction is $\top$.

\begin{center}
\begin{tabular}{@{}l@{\qquad}p{0.53\linewidth}@{}}
\toprule
Definition & Truth condition \\
\midrule
$\dep(\bar x,y):=\bigl(\bigwedge_{i=1}^k\con(x_i)\bigr)\subset\con(y)$
  & $\forall s,s'\in X\,
     \bigl(s(\bar x)=s'(\bar x)\Rightarrow s(y)=s'(y)\bigr)$ \\
\addlinespace
$\exists^1x\,\varphi:=\exists x\,(\con(x)\land\varphi)$
  & $\exists a\in M\,\bigl(X[a/x]\models\varphi\bigr)$ \\
$\forall^1x\,\varphi:=\lnot\exists^1x\,\lnot\varphi$
  & $\forall a\in M\,\bigl(X[a/x]\models\varphi\bigr)$ \\
\bottomrule
\end{tabular}
\end{center}
If $X$ is nonempty, $X[F/x]\models\con(x)$ iff
all the sets $F(s)$ are the same singleton $\{a\}$. If $X$ is
empty, its only supplement is empty and equals $X[a/x]$ for
every $a\in M$. The clause for $\forall^1$ follows by duality.

Let $S$ be a set. A property $A\subseteq\P(S)$ is called \emph{flat}
if $A=\P(R)$ for some $R\subseteq S$. Equivalently, for every
$X\subseteq S$,
\[
  X\in A \iff \{s\}\in A \text{ for every } s\in X.
\]
In particular, every flat property contains the empty team. A formula
is flat if it defines a flat property in every structure and every
context containing its free variables.

Subteam negation acts on properties by
\[
  \slnot A:=\{X\subseteq S | \text{ no nonempty }Y\subseteq X
                              \text{ belongs to }A\}.
\]
Thus, if $\varphi$ defines $A$, then $\slnot\varphi$ defines $\slnot A$.
We call $\ft(A):=\slnot\slnot A$ the \emph{flattening} of $A$ and
write $\ft(\varphi)$ for $\slnot\slnot\varphi$. The following
proposition shows that double subteam negation defines the
flattening operator introduced by Hodges~\cite{Hodges1997Strange}
and studied in \cite{DurandEtAl2025}.

\begin{prop}\label{prop:pointwise}
For $A\subseteq\P(S)$, let $S_A=\{s\in S:\{s\}\in A\}$. Then
\[
  \ft(A)=\P(S_A).
\]
Thus $\ft(A)$ is the unique flat property agreeing with $A$ on
singletons. In particular, $\ft(\varphi)$ is flat, and $\ft(A)=A$
iff $A$ is flat. If $A$ is downward closed, then $\ft(A)=\P(\bigcup A)$.
\end{prop}
\begin{proof}
Since $\slnot A$ is downward closed, $X$ has a nonempty subteam in
$\slnot A$ iff it has a singleton subteam in $\slnot A$. But
$\{s\}\in\slnot A$ iff $\{s\}\notin A$. Hence $X\in\slnot\slnot A$
iff every $s\in X$ belongs to $S_A$, giving $\ft(A)=\P(S_A)$.
A flat property is determined by its singletons. Finally, if $A$ is
downward closed, then $s\in\bigcup A$ iff $\{s\}\in A$, so
$S_A=\bigcup A$.
\end{proof}

Thus $X\models\ft(\varphi)$ iff $\{s\}\models\varphi$ for
every $s\in X$. For a flat property $A=\P(R)$ we have
$\slnot A=\P(S\setminus R)$. In particular, $\slnot(t=u)$
expresses pointwise inequality.

\subsubsection*{Subteam negation and strict negation}

We return to the propositional fragment of
Section~\ref{sec:universal-adjunctions}. For an arbitrary
Boolean algebra $B$ and $A\subseteq B$, the definition of
subteam negation gives
\[
  \slnot A=\{b\in B:\text{there is no }a\in A
                          \text{ with }0<a\leq b\}.
\]
Writing $A^\perp$ for the strict negation of
\cite{EngstromLorimer2023}, we have
\[
  A^\perp=\{b\in B:b\cdot a=0\text{ for all }a\in A\}
         =\slnot(\downarrow A),
\]
where $\downarrow A$ is the downward closure of $A$.
The two negations agree on downward closed properties and
both give downward closed properties. Hence their double
negations have the same fixed points, that is,
$\ft(A)=A$ iff $A^{\perp\perp}=A$.

\subsection{Inclusion, independence, and full team expansion}

We next define Galliani's possibility operator~\cite{Galliani2021Safe}
and inclusion atom~\cite{galliani2012inclusion}.
For tuples of terms $\bar t,\bar u$ of the same length, we
write $\bar t=\bar u$ for the conjunction of the componentwise
equalities. Here $\bar a$ is a tuple of distinct fresh variables
of the same length as $\bar t$, and $\forall^1\bar a$ denotes
successive constant universal quantification over these variables.

\begin{center}
\begin{tabular}{@{}l@{\qquad}l@{}}
\toprule
Definition & Truth condition \\
\midrule
$\Diamond\alpha:=\lnot\slnot\alpha$
  & $\exists Y\subseteq X\,(Y\neq\emptyset\land Y\models\alpha)$ \\
\addlinespace
$\bar t\subseteq\bar u:=
  \forall^1\bar a\,\bigl(\Diamond(\bar t=\bar a)\to\Diamond(\bar u=\bar a)\bigr)$
  & $X(\bar t)\subseteq X(\bar u)$ \\
\bottomrule
\end{tabular}
\end{center}
If $\alpha$ is downward closed, then $X\models\Diamond\alpha$
iff $\{s\}\models\alpha$ for some $s\in X$. In particular,
for any tuple $\bar d$ of elements of $M$ of the appropriate
length,
\[
  X[\bar d/\bar a]\models\Diamond(\bar t=\bar a)
  \iff \bar d\in X(\bar t).
\]
This gives the clause for inclusion.

The same observation allows us to define the conditional
independence atom of Gr\"adel and V\"a\"an\"anen~\cite{GradelVaananen2013Independence}.
Put
\begin{multline*}
  \bar y\perp_{\bar x}\bar z :=
  \forall^1\bar a\,\forall^1\bar b\,\forall^1\bar c\,
  \bigl[\bigl(\Diamond(\bar x=\bar a\land\bar y=\bar b)
  \land\Diamond(\bar x=\bar a\land\bar z=\bar c)\bigr)\\
  \to\Diamond(\bar x=\bar a\land\bar y=\bar b\land\bar z=\bar c)\bigr],
\end{multline*}
where $\bar a,\bar b,\bar c$ consist of distinct fresh variables
of the corresponding lengths. Thus $X\models\bar y\perp_{\bar x}\bar z$
iff for any $s,s'\in X$ with $s(\bar x)=s'(\bar x)$ there is
an $s''\in X$ such that
\[
  s''(\bar x)=s(\bar x),\qquad
  s''(\bar y)=s(\bar y),\qquad
  s''(\bar z)=s'(\bar z).
\]
In particular, $y\perp_{\bar x}y$ is equivalent to
$\dep(\bar x,y)$. If $\bar x$ is empty, we obtain the
unconditional independence atom $\bar y\perp\bar z$.

We can now define the full team expansion used by the universal
quantifier of Dependence Logic and Independence Logic.
Let $\bar u$ enumerate $\FV(\varphi)\setminus\{x\}$ and let $z$
be fresh.

\begin{center}
\begin{tabular}{@{}l@{\qquad}l@{}}
\toprule
Definition & Truth condition \\
\midrule
$\mathrm{Tot}(\bar u,x):=
  \forall^1z\,\bigl(\langle\bar u,z\rangle\subseteq\langle\bar u,x\rangle\bigr)$
  & $X(\bar u,x)=X(\bar u)\times M$ \\
\addlinespace
$\dup x\,\varphi:=
  \exists x\,\bigl(\mathrm{Tot}(\bar u,x)\land\varphi\bigr)$
  & $X[M/x]\models\varphi$ \\
\bottomrule
\end{tabular}
\end{center}
The condition for $\mathrm{Tot}(\bar u,x)$ follows since, for
each $a\in M$, the inclusion atom holds on $X[a/z]$ iff
$X(\bar u)\times\{a\}\subseteq X(\bar u,x)$.

\begin{prop}\label{prop:duplication}
$\M,X\models\dup x\,\varphi$ iff $\M,X[M/x]\models\varphi$.
\end{prop}
\begin{proof}
Any supplement $Y=X[F/x]$ satisfies $Y(\bar u)=X(\bar u)$.
Hence, if $Y\models\mathrm{Tot}(\bar u,x)$, then
\[
  Y(\bar u,x)=X(\bar u)\times M=X[M/x](\bar u,x).
\]
Since all free variables of $\varphi$ occur among $\bar u,x$,
it follows by locality that $Y$ and $X[M/x]$ agree on
$\varphi$. Conversely, $X[M/x]$ is itself a supplement
satisfying totality. This also covers the empty team.
\end{proof}

Since $X[a/x]$ and $X[M/x]$ are supplements of $X$, we have
\[
  \forall x\,\varphi \models
  \forall^1x\,\varphi\land\dup x\,\varphi.
\]
The converse entailment fails: for distinct $x,y$, let
$\varphi:=(x=y)\to\con(x)$. Both conjuncts are then valid,
whereas $\forall x\,\varphi$ is equivalent to $\con(y)$,
since $x=y$ forces $F(s)=\{s(y)\}$.

\subsection{Team Logic and two interpretations of Independence Logic}
\label{sec:team-logic}

As observed in the introduction, requiring each predicate to
denote the powerset of a relation gives us Team Logic. We
first make this precise and then give two interpretations of
Independence Logic in QLTP. In one we flatten the predicate
atoms, and in the other we assume their flatness.

For an ordinary structure $\mathcal N$, let $\mathcal N_{\P}$ be its
\emph{powerset lift}. It has the same domain and constants as
$\mathcal N$ and interprets each predicate $P$ by $\P(P^{\mathcal N})$.
Conversely, the \emph{pointwise reduct} of a property structure
$\M=(M,I)$ is the ordinary structure $\M_{\ft}$ with the same domain
and constants and with
\[
  P^{\M_{\ft}}=\{\bar a\in M^k:\{\bar a\}\in I(P)\}
\]
for each $k$-ary predicate $P$. Thus
$(\mathcal N_{\P})_{\ft}=\mathcal N$. In the other direction,
by Proposition~\ref{prop:pointwise}, $(\M_{\ft})_{\P}$ is
obtained from $\M$ by replacing each $I(P)$ by $\ft(I(P))$.

For a QLTP formula $\varphi$, write
\[
  \mathcal N,X\models_{\mathrm{TL}}\varphi
  \iff
  \mathcal N_{\P},X\models\varphi.
\]
We use $\Gamma\models_{\mathrm{TL}}\varphi$ for the corresponding
consequence relation, distinguishing sentence consequence from
consequence on teams as in Section~2.

This gives a presentation of Team Logic with lax semantics
in the language of QLTP. A formula is \emph{flat in Team Logic}
if it is flat in every structure of the form $\mathcal N_{\P}$.
Throughout the paper, substitutions in Team Logic are made
in this presentation, after expanding abbreviations.

In L\"uck's presentation~\cite{Lueck2018Axiomatizations},
$\con(t)$ is expressed by $\mathord=(t)$ and $\ibot$ by the first-order
contradiction $\exists z\,(z\neq z)$. Predicate atoms are
interpreted pointwise, and the Boolean connectives, split
disjunction and existential quantification have the same
clauses in both presentations.

Conversely, L\"uck's splitting implication is expressed by
$\lnot(\varphi\ilor\lnot\psi)$, and his $\forall x$ and $!x$
are our $\dup x$ and $\forall x$, respectively. The definition
of dependence in Section~\ref{sec:operators} applies also to
terms. First-order formulas in negation normal form are read
using $\slnot$ for the negation of atoms, $\ilor$ for
disjunction and $\dup$ for universal quantification.

L\"uck uses assignments on all variables. The proof of
locality in Section~2 applies also to such teams, and any
team in a finite context can be extended to one of total
assignments by fixing a value for the remaining variables.
Thus, for formulas in a common finite context, L\"uck's
consequence relation corresponds to our consequence on teams.
For the expressive equivalence of Team Logic and first-order
logic with contradictory negation and constancy, see
Galliani~\cite{Galliani2016Strong}.

We use Independence Logic in negation normal form with
conditional independence atoms~\cite{GradelVaananen2013Independence}
and lax semantics~\cite{galliani2012inclusion}. In the
translation $\varphi\mapsto\varphi^b$ we first flatten the
ordinary predicate atoms and then use subteam negation for
negated first-order atoms. Thus
\[
\begin{aligned}
  (P(\bar t))^b      &:= \ft(P(\bar t)), &
  (\neg P(\bar t))^b &:= \slnot\ft(P(\bar t)),\\
  (t=u)^b            &:= t=u, &
  (t\neq u)^b        &:= \slnot(t=u).
\end{aligned}
\]
Translate $\bar y\perp_{\bar x}\bar z$ by the formula defined
in the preceding subsection. Negated independence atoms hold
exactly on the empty team and are translated by $\ibot$.
In the remaining clauses $\lor$ on the left denotes split
disjunction.
\[
\begin{aligned}
  (\varphi\land\psi)^b &:= \varphi^b\land\psi^b, &
  (\varphi\lor\psi)^b  &:= \varphi^b\ilor\psi^b,\\
  (\exists x\,\varphi)^b &:= \exists x\,\varphi^b, &
  (\forall x\,\varphi)^b &:= \dup x\,\varphi^b.
\end{aligned}
\]

A superscript on a set of formulas denotes the set of their
translations. For open formulas we use consequence on teams in a
common finite context containing their free variables.

\begin{thm}\label{thm:il-pointwise}
For every Independence Logic formula $\varphi$, every property
structure $\M$, and every team $X$ whose context contains
$\FV(\varphi)$,
\[
  \M,X\models\varphi^b
  \iff \M_{\ft},X\models_{\rm IL}\varphi.
\]
Consequently,
$\Gamma\models_{\rm IL}\varphi$ iff $\Gamma^b\models\varphi^b$.
\end{thm}
\begin{proof}
By Proposition~\ref{prop:pointwise}, the translations of $P(\bar t)$
and $\neg P(\bar t)$ say, respectively, that every tuple in $X(\bar t)$
belongs to $P^{\M_{\ft}}$ and that none does. Equality and conditional
independence have their usual team clauses. The two logics agree on
conjunction, splitting and supplementation, and
Proposition~\ref{prop:duplication} gives the universal clause.
Induction proves the truth equivalence. The consequence claim
follows since $(\mathcal N_{\P})_{\ft}=\mathcal N$ for every
ordinary structure $\mathcal N$.
\end{proof}

The same translation applies to Inclusion Logic with lax semantics,
using the inclusion formula defined above. For Dependence Logic,
translate dependence atoms as in Section~\ref{sec:operators}
and negated dependence atoms, if included, by $\ibot$.
Since the translation of every Dependence Logic formula is
downward closed, we may replace $\dup$ by $\forall$ throughout,
by Section~\ref{sec:universal-adjunctions}.

For the second translation, put
\[
  (P(\bar t))^\dagger:=P(\bar t),
  \qquad
  (\neg P(\bar t))^\dagger:=\slnot P(\bar t),
\]
and keep the remaining clauses of $b$. Let $\rho$ be the
simultaneous substitution replacing each nonlogical atom
$P(\bar t)$ by $\ft(P(\bar t))$. Thus
$\varphi^b=\rho(\varphi^\dagger)$ up to renaming bound variables.
By Proposition~\ref{prop:pointwise}, $\M_\rho=(\M_{\ft})_{\P}$.
Hence, for every QLTP formula $\psi$, we obtain
from~\eqref{eq:substitution}
\begin{equation}\tag{AF}\label{eq:atomic-flattening}
  \M,X\models\rho\psi
  \iff
  \M_{\ft},X\models_{\mathrm{TL}}\psi.
\end{equation}

The difference is visible under substitution. In the notation
of Proposition~\ref{prop:substitution}, substituting $\psi_P$
for $P$ in the two translations of $P(\bar x_P)$ gives
$\ft(\psi_P)$ under $b$ and $\psi_P$ itself under $\dagger$.
For $\dagger$ we impose flatness by adding a premise for
each predicate. Let $P$ be $k$-ary and let $\bar u$ be a
tuple of $k$ distinct variables.

\begin{center}
\begin{tabular}{@{}l@{\qquad}l@{}}
\toprule
Definition & Truth condition \\
\midrule
$\alpha\iffteam\beta:=(\alpha\subset\beta)\land(\beta\subset\alpha)$
  & $\forall Y\subseteq X\,(Y\models\alpha\Leftrightarrow Y\models\beta)$ \\
\addlinespace
$\Flat(P):=\forall\bar u\,\bigl(P(\bar u)\iffteam\ft(P(\bar u))\bigr)$
  & $\begin{cases}
       I(P)\text{ is flat} & \text{if }X\neq\emptyset,\\
       \emptyset\in I(P) & \text{if }X=\emptyset.
     \end{cases}$ \\
\bottomrule
\end{tabular}
\end{center}
To see that the truth condition for $\Flat(P)$ is correct,
observe that, since the matrix is downward closed, the
universal quantifiers act by full expansion. By locality,
it suffices to consider $\{\emptyset\}$ and the empty team.
Starting from $\{\emptyset\}$ we obtain the full team in
context $\bar u$, whose subteams correspond to all relations
$R\subseteq M^k$. Thus $\Flat(P)$ holds iff
$I(P)=\ft(I(P))=\P(P^{\M_{\ft}})$, that is, iff $I(P)$
is flat. Starting from the empty team we compare $I(P)$
and $\ft(I(P))$ only on the empty relation, which always
belongs to $\ft(I(P))$.

Thus, as a sentence, $\Flat(P)$ plays the same role as the
principal variable axiom for $p$ in LTP
\cite{EngstromLorimer2023}.
Indeed, the principal ideal generated by $R$ in $\P(M^k)$
is precisely $\P(R)$.

For a set $\Sigma$ of nonlogical predicates, write
$\Flat(\Sigma)=\{\Flat(P):P\in\Sigma\}$.

Let $\Sigma$ contain all predicate symbols occurring in the
QLTP formulas in $\Gamma\cup\{\varphi\}$ and write
$\rho\Gamma=\{\rho\gamma:\gamma\in\Gamma\}$. Both for
sentence consequence and for consequence on teams we have
\begin{equation}\tag{FA}\label{eq:tl-flat}
  \Gamma\models_{\mathrm{TL}}\varphi
  \iff
  \rho\Gamma\models\rho\varphi
  \iff
  \Flat(\Sigma)\cup\Gamma\models\varphi.
\end{equation}
The first equivalence follows from~\eqref{eq:atomic-flattening}
and $(\mathcal N_{\P})_{\ft}=\mathcal N$. For the second,
observe that on a nonempty team the flatness premises ensure that
$\M$ and $(\M_{\ft})_{\P}$ agree on all relevant predicates.
On the empty team they ensure that every relevant predicate
atom holds there. Since every split and every supplement of
the empty team yields only empty teams, the two structures
again agree on all relevant formulas. Conversely, every
$\mathcal N_{\P}$ satisfies the premises on every team.

\begin{thm}\label{thm:dl-flatness}
Let $\varphi$ be an Independence Logic formula whose nonlogical
predicates lie in $\Sigma$. If $X$ satisfies $\Flat(\Sigma)$ in $\M$
and its context contains $\FV(\varphi)$, then
\[
  \M,X\models\varphi^\dagger
  \iff \M_{\ft},X\models_{\rm IL}\varphi.
\]
Consequently, for $\Gamma\cup\{\varphi\}$ over $\Sigma$,
\[
  \Gamma\models_{\mathrm{IL}}\varphi
  \iff \Gamma^\dagger\models_{\mathrm{TL}}\varphi^\dagger
  \iff \Flat(\Sigma)\cup\Gamma^\dagger\models\varphi^\dagger.
\]
\end{thm}
\begin{proof}
Under the flatness premises, $\M$ and $(\M_{\ft})_{\P}$
agree on all relevant formulas on $X$, as observed above.
Since the predicate atoms are flat in the latter structure,
$\varphi^\dagger$ and $\varphi^b$ agree there and hence also
on $X$ in $\M$. The truth equivalence follows from
Theorem~\ref{thm:il-pointwise}.

For consequence, the first equivalence follows by taking
$\M=\mathcal N_{\P}$. For the second, apply~\eqref{eq:tl-flat}
to $\Gamma^\dagger$ and $\varphi^\dagger$.
\end{proof}

We can now say exactly which substitutions preserve sentence
validity in Team Logic. 

\begin{prop}\label{prop:flat-substitution}
Let $\sigma$ be as in Proposition~\ref{prop:substitution}.
Then $\sigma$ preserves sentence validity in Team Logic iff
each $\psi_P$ is flat in Team Logic. In this case $\sigma$
preserves both sentence consequence and consequence on teams.
\end{prop}
\begin{proof}
Let $\mathcal N$ be an ordinary structure for the extended
signature and put $\M=\mathcal N_{\P}$. By~\eqref{eq:substitution}
and the truth condition for $\Flat(P)$,
\[
  \M\models\sigma(\Flat(P))
  \iff \M_\sigma\models\Flat(P)
  \iff I_\sigma(P)\text{ is flat}.
\]
The last condition says that $\psi_P$ is flat in $\M$ in
context $\bar x_P$. By locality this suffices, since every
team in context $\FV(\psi_P)$ can be extended to $\bar x_P$
by giving the remaining variables constant values.

Necessity now follows from the validity of $\Flat(P)$ in
Team Logic. Conversely, if each $\psi_P$ is flat in Team
Logic, then $\M_\sigma$ is of the form $\mathcal N'_{\P}$
for some ordinary structure $\mathcal N'$. Thus $\sigma$
preserves both notions of consequence by~\eqref{eq:substitution}.
\end{proof}

\subsection{Elementary team properties and FOT}
\label{sec:fot}

On nonempty teams the logic FOT of Kontinen and Yang defines
precisely the elementary team properties, that is, the properties
expressible by a first-order sentence with an additional relation
symbol naming the team
\cite[Theorems~3.1 and~3.2]{KontinenYang2023Elementary}.
Kontinen and Yang assume that the domain has at least two
elements. We include the one-element case, to which we return
in Section~\ref{sec:constancy}.

The formulas of FOT are built from first-order atoms and
inclusion atoms $\bar x\subseteq\bar y$ using conjunction,
weak disjunction $\mathbin{\dot\lor}$, weak negation $\dot\sim$
and the two constant quantifiers. To obtain $\varphi^{\mathrm f}$,
replace each $P(\bar t)$ by $\ft(P(\bar t))$, read weak
disjunction as Boolean disjunction and put
\[
  (\dot\sim\varphi)^{\mathrm f}:=\ibot\lor\lnot\varphi^{\mathrm f}.
\]
Leave equality, inclusion, conjunction and the constant
quantifiers unchanged. Observe that every FOT formula holds
on the empty team.

\begin{prop}\label{prop:fot-embedding}
For every property structure $\M$, every FOT formula $\varphi$, and
every team $X$ whose context contains $\FV(\varphi)$,
\[
  \M,X\models\varphi^{\mathrm f}
  \iff \M_{\ft},X\models_{\rm FOT}\varphi.
\]
Consequently, for formulas in a common finite context,
$\Gamma\models_{\rm FOT}\varphi$ iff
$\Gamma^{\mathrm f}\models\varphi^{\mathrm f}$.
\end{prop}
\begin{proof}
The equivalence follows by induction on $\varphi$, since
$\ft(P(\bar t))$ gives the pointwise interpretation of
$P(\bar t)$ in $\M_{\ft}$ and weak negation agrees with
$\lnot$ on nonempty teams and always holds on the empty team.
The consequence claim follows since $(\mathcal N_{\P})_{\ft}
=\mathcal N$ for every ordinary structure $\mathcal N$.
\end{proof}

The translation of inquisitive team logic $\mathsf{InqBT}$
\cite{KontinenCiardelli2026InqBT} agrees with
that of FOT on first-order atoms, conjunction,
inquisitive disjunction and the two constant quantifiers. Falsum and
intuitionistic implication are translated by $\ibot$ and
$\subset$, respectively. The operator $[x]$ of the extension
$\mathsf{InqBT}+[x]$ is expressed by $\dup x$.

\section{Second-order expressiveness}\label{sec:second-order}

As in the case of Dependence Logic~\cite{Vaeaenaenen2007}
and Team Logic~\cite{kontinen2011team}, we represent a team $X$
by the relation $X(\bar v)$, where $\bar v$ enumerates its
context. To translate the QLTP atom $P(\bar t)$ we must be
able to express that $X(\bar t)$ belongs to the family $I(P)$.
We therefore allow predicates on relations in our second-order
language.

Fix a relational signature $\La$, possibly with individual
constants. The associated second-order language
$\La_{\mathrm{SO}}$ has the individual constants of $\La$,
individual variables and relation variables of each arity
$k\geq 0$. For each $k$-ary predicate symbol $P$ of $\La$
we introduce a symbol $\widehat P$ taking a $k$-ary relation
as its argument. The atomic formulas are
\[
  t=u,\qquad S(\bar t),\qquad \widehat P(S),
\]
where $S$ is a $k$-ary relation variable and $\bar t$ a
$k$-tuple of terms. We use the classical Boolean connectives
and quantification over individuals and relations.

In a property structure $\M=(M,I)$ we use full second-order
semantics. Individual variables range over $M$, constants
have their given values and $k$-ary relation variables range
over $\P(M^k)$. If $S$ is interpreted as
$A\subseteq M^k$, then $\widehat P(S)$ holds iff $A\in I(P)$.
The families $I(P)$ are fixed by the structure. We do not
quantify over them.

In ordinary second-order logic over $\La$ we have atoms
$P(\bar t)$ in place of $\widehat P(S)$. The two languages
coincide when $\La$ has no predicate symbols.

If $\Theta(R)$ has at most the $k$-ary relation variable $R$
free and $A\subseteq M^k$, we write
$\M,A\models_{\mathrm{SO}}\Theta(R)$ if $\Theta(R)$ holds
in $\M$ when $R$ is interpreted as $A$. We use the same
notation for ordinary structures.

We shall see that on nonempty teams QLTP and
$\La_{\mathrm{SO}}$ have the same expressive power.
The translation from QLTP to $\La_{\mathrm{SO}}$ also
applies to the empty team.

\subsection{From QLTP to second-order logic}

\begin{prop}\label{prop:so-upper}
Let $\varphi$ be a QLTP formula in $\La$ and let $\bar v$ enumerate
a finite context $V$ containing $\FV(\varphi)$. From $\varphi$ and
$\bar v$ one can effectively construct an $\La_{\mathrm{SO}}$-formula
$\mathsf{Sat}^V_\varphi(R)$ whose only free variable is the
$|V|$-ary relation variable $R$. For every $\La$-property structure
$\M$ and every team $X$ in context $V$,
\[
  \M,X\models\varphi
  \iff
  \M,X(\bar v)\models_{\mathrm{SO}}\mathsf{Sat}^V_\varphi(R).
\]
Moreover, $\mathsf{Sat}^V_\varphi(R)$ can be chosen so that
no relation quantifier occurs in the scope of an individual
quantifier.
\end{prop}

\begin{proof}
We argue by induction on $\varphi$ for all choices of $V$
and $\bar v$ as above. The enumeration is implicit in
$\mathsf{Sat}^V_\varphi(R)$. Fix a property structure $\M=(M,I)$
and a team $X$ in context $V$, and interpret $R$ as $X(\bar v)$.
All auxiliary variables are fresh.

For a $k$-ary predicate $P$, let $S$ be a $k$-ary relation
variable and $\bar z$ a tuple of $k$ distinct variables. Put
\[
  \mathsf{Sat}^V_{P(\bar t)}(R):=
  \exists S\Bigl(
    \forall\bar z\bigl(S(\bar z)\leftrightarrow
      \exists\bar v\,(R(\bar v)\land\bar z=\bar t)\bigr)
    \land\widehat P(S)\Bigr).
\]
The first conjunct forces $S$ to be interpreted as $X(\bar t)$,
and the second says that this relation belongs to $I(P)$.
We omit empty blocks of quantifiers and take the empty
conjunction to be true. In particular, for $k=0$ the first
conjunct reduces to $S()\leftrightarrow\exists\bar v\,R(\bar v)$.

For the remaining atoms we put
\begin{align*}
  \mathsf{Sat}^V_{t=u}(R)
    &:= \forall\bar v\,(R(\bar v)\to t=u),\\
  \mathsf{Sat}^V_{\con(t)}(R)
    &:= \exists a\,\forall\bar v\,(R(\bar v)\to t=a),\\
  \mathsf{Sat}^V_{\ibot}(R)
    &:= \lnot\exists\bar v\,R(\bar v).
\end{align*}
Observe that the constancy clause also gives the correct result
on the empty team, since $M$ is nonempty.

The translation commutes with $\lnot$ and $\land$. For teams
$X,Y,Z$ in context $V$ we have $X=Y\cup Z$ iff
$X(\bar v)=Y(\bar v)\cup Z(\bar v)$. Thus for split
disjunction we put
\[
\begin{aligned}
  \mathsf{Sat}^V_{\psi\ilor\theta}(R):=
  \exists S\exists T\bigl(
    &\forall\bar v\,(R(\bar v)\leftrightarrow
                         (S(\bar v)\lor T(\bar v)))\\
    &{}\land\mathsf{Sat}^V_\psi(S)
     \land\mathsf{Sat}^V_\theta(T)\bigr).
\end{aligned}
\]

For existential quantification, put $U=V\setminus\{x\}$ and
$W=V\cup\{x\}$. Let $\bar u$ be obtained from $\bar v$ by
omitting $x$ if it occurs. In translating $\psi$ we enumerate
$W$ by $\langle\bar u,x\rangle$. Let $S$ have arity $|W|$ and put
\[
\begin{aligned}
  \mathsf{Sat}^V_{\exists x\,\psi}(R):=
  \exists S\Bigl(
    &\bigl[\forall\bar u\,\bigl((\exists x\,R(\bar v))
          \leftrightarrow(\exists x\,S(\bar u,x))\bigr)\bigr]\\
    &{}\land\mathsf{Sat}^{W}_\psi(S)\Bigr).
\end{aligned}
\]
If $x\notin V$, the quantifier in $\exists x\,R(\bar v)$
is vacuous and may be omitted since $M$ is nonempty.
Thus the first conjunct says precisely that $Y(U)=X(U)$,
where $Y$ is the team represented by $S$.
Every supplement of $X$ at $x$ has this property. Conversely,
if $Y(U)=X(U)$, put $F(s)=\{a\in M:s[a/x]\in Y\}$ for
$s\in X$. Then each $F(s)$ is nonempty and $X[F/x]=Y$.
This also covers the case $X=\emptyset$, since then
$Y=\emptyset$. The claim follows by the induction hypothesis.

In each clause the scope of every individual quantifier is
a first-order formula, proving the last assertion.
\end{proof}

For Team Logic this gives a translation into ordinary
second-order logic on all teams. Indeed, let $\mathcal N$
be an ordinary $\La$-structure and $P$ a $k$-ary predicate
symbol. Since $I(P)=\P(P^{\mathcal N})$ in $\mathcal N_{\P}$,
we have, for every $A\subseteq N^k$,
\[
  \mathcal N_{\P},A\models_{\mathrm{SO}}\widehat P(S)
  \iff A\subseteq P^{\mathcal N}
  \iff \mathcal N,A\models_{\mathrm{SO}}
       \forall\bar z\,(S(\bar z)\to P(\bar z)).
\]
This replacement can be made in any $\La_{\mathrm{SO}}$-formula.

\subsection{From second-order logic to QLTP}
\label{sec:so-lower}

In the converse translation we represent individuals by
variables having a constant value throughout the team.
To represent a $k$-ary relation we use a tuple $\bar u$ of
$k$ fresh variables. By successive supplementation of a
nonempty team we can obtain any nonempty $k$-ary relation
as the set of values of $\bar u$. The empty relation has
to be treated separately.

\begin{thm}\label{thm:so-lower}
Let $\Theta(R)$ be an $\La_{\mathrm{SO}}$-formula with at most
the $n$-ary relation variable $R$ free, and let $\bar x$ be a
tuple of $n$ distinct variables. From $\Theta$ and $\bar x$ one
can effectively construct a QLTP formula $\Theta^{\mathrm t}(\bar x)$
with free variables among $\bar x$ such that, for every
$\La$-property structure $\M$ and every nonempty team $X$ whose
context contains the variables in $\bar x$,
\[
  \M,X(\bar x)\models_{\mathrm{SO}}\Theta(R)
  \iff
  \M,X\models\Theta^{\mathrm t}(\bar x).
\]
\end{thm}

\begin{proof}
By locality we may first restrict $X$ to the variables in $\bar x$.
We may assume that $\Theta$ is written using only $\lnot$, $\land$
and existential quantification over individuals and relations,
and that all bound variables are distinct and different from
$R$ and the variables in $\bar x$.

For each bound $k$-ary relation variable $S$, choose a tuple
$\bar u_S$ of $k$ distinct fresh variables, and put
$\bar u_R=\bar x$. The tuples for different relation
variables are pairwise disjoint and avoid all individual variables
of $\Theta$. The idea is to represent the interpretation
of $S$ by the relation $Y(\bar u_S)$, where $Y$ is the team on
which the translated formula is evaluated. Since $Y$ is nonempty,
we need to keep track of which relation variables are interpreted
as the empty relation.

We therefore define a translation $\tau_E$, where $E$ is a set
of relation variables interpreted as the empty relation. At a
subformula, $E$ records only choices already made by surrounding
quantifiers. In particular $S\notin E$ when we translate
$\exists S\,\psi$.
For the atomic formulas involving relations, put
\[
\begin{array}{c|cc}
  & S\notin E & S\in E \\[2pt]
  \hline
  \rule{0pt}{2.6ex}\tau_E(S(\bar t))
    & \Diamond(\bar u_S=\bar t)
    & \bot \\[3pt]
  \tau_E(\widehat P(S))
    & P(\bar u_S)
    & \uparrow(\ibot\land\exists\bar z\,P(\bar z))
\end{array}
\]
where $\bar z$ is a tuple of fresh variables of the arity of $P$.

The translation leaves equality unchanged and commutes with
$\lnot$ and $\land$. For the quantifiers, put
\begin{align*}
  \tau_E(\exists y\,\psi)
    &:= \exists^1y\,\tau_E(\psi),\\
  \tau_E(\exists S\,\psi)
    &:= \tau_{E\cup\{S\}}(\psi)
        \lor \exists\bar u_S\,\tau_E(\psi).
\end{align*}
Finally, let
\[
  \Theta^{\mathrm t}(\bar x):=\tau_{\emptyset}(\Theta).
\]

For each subformula $\psi$ of $\Theta$, a simple induction
shows that the free variables of $\tau_E(\psi)$ are among
the free individual variables of $\psi$ and the variables
in $\bar u_S$ for relation variables $S$ free in $\psi$
with $S\notin E$. In particular, no variable in $\bar u_S$
occurs free in $\tau_{E\cup\{S\}}(\psi)$.

Fix a property structure $\M$ and let $Y$ be a nonempty
team whose context contains the variables just described.
We may assume that the variables bound in $\tau_E(\psi)$
are outside this context. Suppose that the free individual
variables of $\psi$ are constant on $Y$ and interpret them
by their respective values. Interpret each free relation
variable $S$ of $\psi$ by
\[
  \begin{cases}
    Y(\bar u_S) & \text{if }S\notin E,\\
    \emptyset   & \text{if }S\in E.
  \end{cases}
\]
We show by induction on $\psi$ that $\M,Y\models\tau_E(\psi)$
iff $\psi$ holds in $\M$ under these interpretations.

Suppose first that $S\notin E$. Since the terms in $\bar t$
have constant values on $Y$, the formula
$\Diamond(\bar u_S=\bar t)$ expresses precisely that the
tuple of these values belongs to $Y(\bar u_S)$. Moreover,
$P(\bar u_S)$ holds iff $Y(\bar u_S)\in I(P)$.
If $S\in E$, the atom $S(\bar t)$ is always false, and
\[
  \M,Y\models\uparrow(\ibot\land\exists\bar z\,P(\bar z))
  \iff \emptyset\in I(P),
\]
since the only subteam satisfying $\ibot$ is the empty team,
which remains empty under existential quantification.

The cases of equality and the Boolean connectives are immediate.
For $\exists y\,\psi$, the teams $Y[a/y]$, with $a\in M$,
give all possible values to $y$ while preserving the previous
interpretations.

Consider $\exists S\,\psi$, where $S$ is $k$-ary. The first
disjunct accounts for the empty relation. In the second,
the teams $Z$ obtained by successively supplementing $Y$
at the variables in $\bar u_S$ are precisely the teams in
the extended context satisfying $Z(\dom(Y))=Y$. This follows
by applying the observation in Section~\ref{sec:universal-adjunctions}
to one variable at a time, projecting away the variables
in reverse order.

Thus all previous interpretations are preserved and
$Z(\bar u_S)$ is nonempty. Conversely, for any nonempty
$A\subseteq M^k$ the team
\[
  Z=\{s[\bar a/\bar u_S]:s\in Y,\ \bar a\in A\}
\]
satisfies $Z(\dom(Y))=Y$ and $Z(\bar u_S)=A$. This also
covers $k=0$, when $Z=Y$ and $A=\{\emptyset\}$.
By the induction hypothesis the way in which the values of
$\bar u_S$ are paired with the assignments in $Y$ is immaterial.
Thus the second disjunct accounts for precisely the nonempty
interpretations of $S$.

Taking $Y=X$ and $E=\emptyset$ proves the theorem.
\end{proof}

\begin{cor}\label{cor:so-empty-team}
Let $\Theta(R)$ be an $\La_{\mathrm{SO}}$-formula with at most
$R$ free. Then $\Theta(R)$ is expressible in QLTP on all
teams iff, when $R$ is empty, its truth depends only on
which of the families $I(P)$ contain the empty relation.
\end{cor}
\begin{proof}
Necessity follows from Lemma~\ref{lem:empty-team}.
Conversely, since only finitely many predicate symbols occur
in $\Theta$, its truth when $R$ is empty is given by a
Boolean combination of the statements $\emptyset\in I(P)$.
We may compute this combination by considering one-element
structures. Replace each such statement by
$\exists z\,P(z,\ldots,z)$, with $z$ fresh, to obtain $B$.
By Theorem~\ref{thm:so-lower} the required formula is
\[
  (\lnot\ibot\land\Theta^{\mathrm t})\lor(\ibot\land B).\qedhere
\]
\end{proof}

In the empty signature all structures agree on the empty
team. Thus, for example, no QLTP formula defines the
property $|M|\geq 2$ on all teams.

\subsubsection*{Team Logic}

The translation in Theorem~\ref{thm:so-lower} applies also
to ordinary second-order formulas if we add the clause
\[
  \tau_E(P(\bar t)):=\ft(P(\bar t))
\]
for predicate symbols $P$ of $\La$. Indeed, since the terms
in $\bar t$ have constant values on the nonempty team under
consideration, this gives precisely the interpretation of
$P(\bar t)$ in $\M_{\ft}$.

Since $(\mathcal N_{\P})_{\ft}=\mathcal N$, we thus recover,
using also Proposition~\ref{prop:so-upper}, the result of
Kontinen and Nurmi~\cite{kontinen2011team} that Team Logic
and full second-order logic define precisely the same
properties of nonempty teams.\footnote{The converse translation also works
with their single-valued supplementation.
For $S$ of arity $k$, replace the second disjunct in the
clause for $\exists S\,\psi$ by $!\bar z\,\exists\bar u_S\,\tau_E(\psi)$,
where $!$ is their full team expansion and $\bar z$ consists
of $k$ distinct fresh variables. This preserves all previous
interpretations and gives a nonempty relation as the set of
values of $\bar u_S$. To obtain any nonempty $A\subseteq M^k$,
fix $\bar a\in A$ and assign to $\bar u_S$, coordinate by
coordinate, the value of $\bar z$ if it belongs to $A$ and
$\bar a$ otherwise. We keep $\bar z$ in the context throughout
the evaluation of $\tau_E(\psi)$, so the induction requires
no appeal to locality.}

By Lemma~\ref{lem:empty-team}, the truth
value of a Team Logic formula on the empty team is independent
of the structure, since every $\P(P^{\mathcal N})$ contains
the empty relation. Thus $\Theta(R)$ is expressible in Team
Logic on all teams iff its truth value when $R$ is empty is
independent of $\mathcal N$. For the converse, it suffices to
adjust the translation by disjoining $\ibot$ or conjoining
$\lnot\ibot$, as appropriate.

Since sentences are evaluated on $\{\emptyset\}$, we may
replace the nullary atom $R()$ by truth in the translation
of Proposition~\ref{prop:so-upper}. Conversely, the translation
of a second-order sentence in Theorem~\ref{thm:so-lower}
has no free variables. Thus QLTP and $\La_{\mathrm{SO}}$
have the same expressive power at the level of sentences,
as do Team Logic and ordinary second-order logic. In the
empty signature all four coincide.

\begin{cor}\label{cor:concrete-incompleteness}
Already in the empty signature, QLTP sentence consequence is
noncompact and the set of valid QLTP sentences is not recursively
enumerable.
\end{cor}
\begin{proof}
The usual arguments for second-order logic apply, since the
translation in Theorem~\ref{thm:so-lower} is effective.
\end{proof}

\subsection{The role of constancy}\label{sec:constancy}

In the proof of Theorem~\ref{thm:so-lower} we used the
constancy atom to quantify over individuals. We now consider
the expressive power of the fragment obtained by omitting
this atom.

Call a formula \emph{constancy-free} if, after expanding all
abbreviations, it contains no occurrence of $\con(t)$.
For a first-order formula $\alpha$ in negation normal form,
we henceforth write $\alpha^b$ for the translation of
Section~\ref{sec:team-logic} with $\forall$ in place of $\dup$.
As observed after Theorem~\ref{thm:il-pointwise}, we may
make this replacement since the translations of all
subformulas of $\alpha$ are downward closed. Thus $\alpha^b$
is constancy-free and
\[
  \M,X\models\alpha^b
  \iff
  \M_{\ft},s\models\alpha\text{ for every }s\in X.
\]

\begin{cor}\label{cor:constancy-free}
From every constancy-free QLTP formula $\varphi$ we can
effectively construct a Boolean combination $\psi$ of
translations $\alpha^b$ of first-order formulas, with
$\FV(\psi)\subseteq\FV(\varphi)$,
such that for every ordinary structure $\mathcal N$ and every
team $X$ whose context contains $\FV(\varphi)$,
\[
  \mathcal N_{\P},X\models\varphi
  \iff
  \mathcal N_{\P},X\models\psi.
\]
\end{cor}

\begin{proof}
By Section~\ref{sec:team-logic}, in structures of the form
$\mathcal N_{\P}$ we may read $\varphi$ as a formula of
L\"uck's $\mathrm{FO}(\sim)$, first-order logic with
contradictory negation. By
\cite[Theorem~7.5]{Lueck2018Axiomatizations}, we can reduce
it to a Boolean combination of first-order formulas evaluated
pointwise. This introduces no new free variables, as observed
in the proof of \cite[Theorem~7.8]{Lueck2018Axiomatizations}.
Put each first-order formula $\alpha$ in negation normal form
and replace it by $\alpha^b$, using
$(\mathcal N_{\P})_{\ft}=\mathcal N$.
\end{proof}

Conversely, every such Boolean combination is constancy-free.
Thus in Team Logic the constancy-free sentences have precisely
the expressive power of first-order sentences, since we
evaluate sentences on $\{\emptyset\}$.

The atom $\con(x)$ cannot be defined in this fragment,
even in Team Logic. Let $\mathcal N$ have domain $\{a,b,c\}$,
with all constants interpreted as $c$ and all predicates
as empty relations. Let $s$ and $s'$ be assignments on
$\{x\}$ with $s(x)=a$ and $s'(x)=b$. Since interchanging
$a$ and $b$ is an automorphism of $\mathcal N$, the teams
$\{s\}$ and $\{s,s'\}$ agree in $\mathcal N_{\P}$ on every
$\alpha^b$ with free variables among $\{x\}$. By
Corollary~\ref{cor:constancy-free} they therefore agree on
every constancy-free formula in this context, although only
$\{s\}$ satisfies $\con(x)$.

Constancy and constant existential quantification are
interdefinable. Indeed, for any term $t$ and fresh $y$,
\[
  \con(t) \quad\text{is equivalent to}\quad \exists^1y\,(y=t).
\]
Thus adding constant existential quantification to the
constancy-free fragment gives us all of QLTP. We next
consider the restriction of constant quantification to
an initial block of quantifiers.

Let $\bar x$ enumerate a fixed finite context. A formula
is in \emph{constant prefix form} if it can be written as
\begin{equation}\tag{CPF}\label{eq:fot-prefix}
  H_1^1y_1\cdots H_m^1y_m\,\psi(\bar x,\bar y),
\end{equation}
where $H_i\in\{\exists,\forall\}$ and $\psi$ is constancy-free.
The prefix may be empty and $\psi$ may contain ordinary
quantifiers.

\begin{prop}\label{prop:fot-prefix}
In Team Logic the formulas in constant prefix form define
precisely the elementary properties of nonempty teams.
\end{prop}
\begin{proof}
Let $\mathcal N'$ expand $\mathcal N$ by interpreting a fresh
relation symbol $R$ as $X(\bar x)$. We may assume that the
variables in $\bar y$ are distinct and do not occur in $\bar x$.
By Corollary~\ref{cor:constancy-free}, we may take $\psi$ to
be a Boolean combination of formulas $\alpha^b(\bar x,\bar y)$.
For every $\bar a\in N^m$ we have
\[
  \mathcal N_{\P},X[\bar a/\bar y]\models\alpha^b
  \iff
  \mathcal N'\models
  \forall\bar x\,(R(\bar x)\to\alpha(\bar x,\bar a)).
\]
This holds also when $X$ is empty, since both sides are then
vacuously true. Keeping the Boolean connectives and replacing
each $H_i^1$ by $H_i$ gives the desired first-order sentence.

Conversely, let $\Theta(R)$ be a first-order sentence in
prenex normal form with bound variables distinct from those
in $\bar x$. Replace its quantifiers by the corresponding
constant quantifiers, use the Boolean connectives of QLTP
and leave the atoms of $\La$ unchanged. Replace $R(\bar t)$ by
\[
  \Diamond(\bar x=\bar t).
\]
Since the terms in $\bar t$ have constant values throughout
the nonempty team, this says precisely that the tuple of
these values belongs to $X(\bar x)$. For the same reason the
atoms of $\La$ have their usual first-order meaning. For
nullary $R$ we may use $\lnot\ibot$.
\end{proof}

The proof shows that we may take $\psi$ to be quantifier-free.
For sentences we may instead dispense with the constant
prefix if we allow ordinary quantifiers in $\psi$, by
Corollary~\ref{cor:constancy-free}. For open formulas
this is in general impossible, as $\con(x)$ shows.

\subsubsection*{The connection with FOT}

On nonempty teams the formulas in constant prefix form
define in Team Logic precisely the properties definable in FOT,
by Proposition~\ref{prop:fot-prefix} and the result of Kontinen
and Yang recalled in Section~\ref{sec:fot}.\footnote{On a
one-element domain every nonempty team is a singleton.
Inclusion then reduces to tuple equality, $R$ is the full
relation and the weak connectives and constant quantifiers
have their classical meanings. In translating to first-order
logic we may universally close the remaining free variables.
We may combine the two cases using $\forall u\forall v\,(u=v)$
in first-order logic and $\forall^1u\forall^1v\,(u=v)$ in FOT.}

On the empty team every FOT formula holds. For formulas in
constant prefix form either truth value is possible,
but it must be independent of the structure, by
Section~\ref{sec:so-lower}. Indeed, we may replace $\psi$ by
$\ibot\lor\psi$ or $\lnot\ibot\land\psi$ without affecting
truth on nonempty teams.

\subsubsection*{Subteam implication}

The properties definable in FOT are not closed under subteam
implication, even over finite structures in the empty signature.
Consider the following variant of the $\mathsf{InqBT}$ example
of Kontinen and Ciardelli~\cite{KontinenCiardelli2026InqBT}:
\[
  \bigl(\dep(x,y)\land\dep(y,x)\bigr)
  \subset \exists^1z\,\slnot(x=z).
\]
The antecedent says that $X(x,y)$ is the graph of a partial
injection and the consequent that $X(x)\ne M$. Both properties
are elementary and hold on the empty team, so both are
FOT-definable. The implication says that $X(x,y)$ contains
no graph of an injection $M\to M$.

Let $M$ be the disjoint union of two nonempty finite sets
$A$ and $B$, and put $X(x,y)=(A\times B)\cup(B\times A)$.
The implication holds iff $|A|\ne|B|$, since a bijection
interchanging the parts exists iff they have the same size.
Yet for every $r\geq 1$ the complete bipartite graphs with
part sizes $r,r$ and $r,r+1$ agree on all first-order
sentences of quantifier rank at most $r$, since in the
ordinary Ehrenfeucht--Fra\"iss\'e game Player II can match
fresh elements in corresponding parts for $r$ rounds.
Thus the implication has no equivalent in constant prefix form.

Adding subteam implication and full team expansion to FOT
gives us the expressive power of second-order logic at the
level of sentences. Indeed, by
\cite[Theorem~4.4]{EngstromKontinen2026FOT}, every ordinary
second-order sentence over $\M_{\ft}$ can be expressed by
$\dup\bar u\,\theta^{\mathrm f}(\bar u)$ for some formula
$\theta$ of $\mathrm{FOT}(\to_{\mathrm i})$, since $\dup\bar u$
expands $\{\emptyset\}$ to the full team in context $\bar u$.
Here we extend the translation of Section~\ref{sec:fot} by
reading $\bar x\neq\bar y$ as $\slnot(\bar x=\bar y)$ and
$\to_{\mathrm i}$ as $\subset$. Up to sentence equivalence
we thus obtain precisely the QLTP sentences whose truth
depends only on $\M_{\ft}$, since any such sentence may be
evaluated in $(\M_{\ft})_{\P}$ and translated into ordinary
second-order logic by Section~\ref{sec:so-lower}.

\section{A normal form for QLTP}\label{sec:normal}

As we have seen, a prefix of constant quantifiers followed
by a constancy-free matrix does not suffice to express every
QLTP formula. We shall show that it suffices to add a block
of ordinary quantifiers before the constant ones. We may
then even require the matrix to be quantifier-free.

We say that a formula is in \emph{two-block normal form}
if it can be written as
\begin{equation}\tag{2NF}\label{eq:two-prefixes}
  Q_1u_1\cdots Q_ku_k\,H_1^1y_1\cdots H_m^1y_m\,\psi,
\end{equation}
where $Q_i,H_j\in\{\exists,\forall\}$ and either block may
be empty. We require $\psi$ to be a Boolean combination of
equalities, predicate atoms, $\ibot$ and formulas of the two forms
\[
  \Diamond(\bar v=\bar t)
  \qquad\text{and}\qquad
  \uparrow\bigl(\ibot\land P(z,\ldots,z)\bigr).
\]
Here $\bar v$ is a tuple of variables, each term in $\bar t$
is an individual constant or a variable bound by a constant
quantifier, and $z$ is bound by a constant quantifier.
Thus $\psi$ is quantifier-free and constancy-free.

\begin{thm}[Normal form]\label{thm:two-prefixes}
Every QLTP formula $\varphi$ is equivalent, in every property
structure and on every team, to a formula in two-block normal
form with the same free variables. Such a formula can be
constructed effectively.
\end{thm}

\begin{proof}
Let $\bar x$ enumerate $V=\FV(\varphi)$. We first consider
nonempty teams. The idea is to translate $\varphi$ into
second-order logic and then back into QLTP.

After expanding all abbreviations in $\varphi$, put
$\Theta(R)=\mathsf{Sat}^V_\varphi(R)$ as in
Proposition~\ref{prop:so-upper}. The crucial observation is
that no relation quantifier in $\Theta$ occurs in the scope
of an individual quantifier. In the converse translation of
Theorem~\ref{thm:so-lower}, individual quantifiers give rise
to constant quantifiers and relation quantifiers to ordinary
quantifiers, with the empty relation treated separately.

We make one change to the converse translation. Let $z$ be
fresh and work for the moment in the context $V\cup\{z\}$.
By locality, adding $z$ does not affect the truth of
$\varphi$. As in Theorem~\ref{thm:so-lower}, choose the
bound individual variables of $\Theta$ outside this context.
When $S$ is interpreted as the empty relation, translate
$\widehat P(S)$ by
\[
  \uparrow(\ibot\land P(z,\ldots,z))
  \qquad\text{in place of}\qquad
  \uparrow(\ibot\land\exists\bar w\,P(\bar w)).
\]
Both formulas say that $\emptyset\in I(P)$, since the only
subteam satisfying $\ibot$ is empty and remains empty under
supplementation. For nullary $P$ the formula reads
$\uparrow(\ibot\land P())$.

All other atomic clauses already have the required form.
In particular, when $S$ is interpreted as a nonempty
relation, $S(\bar t)$ and $\widehat P(S)$ are translated
by $\Diamond(\bar u_S=\bar t)$ and $P(\bar u_S)$,
respectively. Since $\Theta$ has no free individual
variables, all variables in $\bar t$ are bound by constant
quantifiers.

Rename the bound variables of the translation so that they
are all distinct and outside $V\cup\{z\}$. This applies also
to different copies of the same subformula. By locality,
if $u$ is not free in $\beta$, then
\[
  (\exists u\,\alpha)\land\beta
  \quad\text{is equivalent to}\quad
  \exists u\,(\alpha\land\beta).
\]
The same holds for Boolean disjunction and for the other
three quantifiers, since every team admits a supplement and
the domain is nonempty. Passing a negation interchanges a
quantifier with its dual.

After the modification above, no quantifier occurs within
a split disjunction and no ordinary quantifier occurs in
the scope of a constant quantifier. We may therefore bring
first the ordinary quantifiers and then the constant ones
to the front, moving them only across Boolean connectives.
Let $\psi_0$ be the resulting matrix.

Recall that $\varepsilon(\varphi)$ is the propositional
formula describing the truth of $\varphi$ on the empty
team, as defined before Lemma~\ref{lem:empty-team}.
Let $B_z$ be obtained from $\varepsilon(\varphi)$ by replacing
each $p_P$ by $P(z,\ldots,z)$ of the appropriate arity and
truth by $\top$. By the lemma, $B_z$ agrees with $\varphi$
on the empty team.

Every team obtained in evaluating the prefix is empty iff
the original team is empty. We may therefore put
\[
  \psi:=(\lnot\ibot\land\psi_0)\lor(\ibot\land B_z).
\]
If $z$ occurs in $\psi$, append $\exists^1z$ to the second
block. In $\psi_0$ the variable $z$ occurs only in formulas
expressing $\emptyset\in I(P)$, and $B_z$ matters only on
the empty team. Thus $Y$ and $Y[a/z]$ agree on $\psi$ for
every team $Y$ in the context of the matrix and every $a\in M$.
By locality we may now omit $z$ from the initial context.

Finally, the only free variable of $\Theta$ is $R$.
It occurs only in atoms $R(\bar t)$, since in
Proposition~\ref{prop:so-upper} each $\widehat P$ is
applied to a fresh bound relation variable.
As $R$ denotes $X(\bar x)$ for nonempty $X$, each such
atom gives rise to $\Diamond(\bar x=\bar t)$. Thus the
free variables are precisely those in $\bar x$, and they
occur only in subformulas of this form.
\end{proof}

For example, let $P$ be unary and $u,z$ distinct fresh
variables. Then $\uparrow P(x)$ is equivalent to
\[
  \exists u\,\forall^1z\,\Bigl(
    \uparrow(\ibot\land P(z))\lor
    \bigl(P(u)\land(\Diamond(u=z)\to\Diamond(x=z))\bigr)
  \Bigr).
\]
Indeed, $\uparrow P(x)$ says that some $A\subseteq X(x)$
belongs to $I(P)$. The first disjunct accounts for
$A=\emptyset$. For $X\ne\emptyset$, let $Y=X[F/u]$ and
put $A=Y(u)$. Since $Y(x)=X(x)$, the second disjunct holds
for every value of $z$ iff $A\in I(P)$ and $A\subseteq X(x)$.
Every nonempty $A\subseteq M$ arises in this way by taking
$F(s)=A$ for all $s\in X$. On the empty team both formulas
hold iff $\emptyset\in I(P)$.

\subsection{Elimination of split disjunction}
\label{sec:possibility}

In~\eqref{eq:two-prefixes}, split disjunction has only two
uses. The formula $\Diamond(\bar v=\bar t)$ says that
$\bar v=\bar t$ holds on some singleton subteam of $X$,
and $\uparrow(\ibot\land P(z,\ldots,z))$ says that
$\emptyset\in I(P)$.%

Let $\M^-$ be obtained from $\M$ by removing $\emptyset$
from the interpretation of each predicate symbol.

\begin{cor}\label{cor:possibility}
A QLTP formula $\varphi$ is equivalent on all teams to a
formula in the language obtained by taking $\Diamond$ as
primitive in place of $\ilor$ iff for every property
structure $\M$ and every nonempty team $X$ with
$\FV(\varphi)\subseteq\dom(X)$,
\[
  \M,X\models\varphi
  \iff
  \M^-,X\models\varphi.
\]
Every Team Logic formula has such an equivalent in Team Logic.
\end{cor}
\begin{proof}
If $X$ is nonempty, so is $X(\bar t)$, even for the empty
tuple. Thus $\M$ and $\M^-$ agree on all atoms on nonempty teams.
One direction follows by induction, since supplementation
preserves nonemptiness and $\Diamond$ ranges over nonempty
subteams.

Conversely, put $\varphi$ in two-block normal form by
Theorem~\ref{thm:two-prefixes} and replace each
$\uparrow(\ibot\land P(z,\ldots,z))$ by
$\ibot\land P(z,\ldots,z)$. On the empty team this changes
nothing. On nonempty teams the replacement is false in $\M$,
just as the original subformula is in $\M^-$. Thus the new
matrix in $\M$ agrees with the old one in $\M^-$ on nonempty
teams. Both observations carry over to the whole formula,
since a team and its supplements are either all empty or
all nonempty. The claim follows by hypothesis.

For Team Logic we instead replace each
$\uparrow(\ibot\land P(z,\ldots,z))$ by $\top$, since
$\emptyset\in\P(P^{\mathcal N})$ for every $\mathcal N$.
\end{proof}

Returning to the example preceding this subsection, let
$I(P)=\{\emptyset\}$. Then $\uparrow P(x)$ holds on every
team in $\M$ and on none in $\M^-$. Thus in QLTP we cannot
in general dispense with $\ilor$.

Even in Team Logic there is no \emph{uniform} definition of
$\ilor$ in the smaller language. Otherwise we could
define $\alpha\ilor\top$ for every sentence $\alpha$ by
substituting $\alpha$ for a nullary predicate $P$ in a
fixed formula $\theta$ of this language. Since $\ibot$
and $\bot$ agree on all nonempty teams, so do
$\theta[\ibot/P]$ and $\theta[\bot/P]$, by the same
induction as above. But $\ibot\ilor\top$ holds on every
team and $\bot\ilor\top$ on none.

\subsection{Quantifier prefixes and FOT}\label{sec:lift-prefix}

In~\eqref{eq:two-prefixes} the formula following the
ordinary quantifiers is in constant prefix form. Thus, by
Proposition~\ref{prop:fot-prefix} and the discussion following
it, we may replace this part in Team Logic by the translation
of an FOT formula, provided that we start with a nonempty
team. Indeed, supplementation preserves nonemptiness.

We now consider how the expressive power depends on the
prefix of ordinary quantifiers. Let $\bar x$ enumerate a
fixed finite context. In the second column below we use
ordinary first- and second-order logic with an additional
relation $R$ interpreted as $X(\bar x)$.

For $n\geq 1$, $\Sigma^1_n$ and $\Pi^1_n$ denote the
fragments with $n$ alternating blocks of relation quantifiers,
beginning with $\exists$ and $\forall$, respectively,
followed by a first-order matrix.

\begin{cor}\label{cor:eso-prefix}
Let $\theta$ range over FOT formulas and $\Pi$ over prefixes
of ordinary quantifiers. In Team Logic the formulas
$\Pi\,\theta^{\mathrm f}$ define precisely the properties
in the second column that hold on the empty team in every
structure.
\begin{center}
\normalfont
\begin{tabular}{@{}ll@{}}
\toprule
Prefix $\Pi$ & Definable team properties \\
\midrule
Empty & First-order \\
$n$ alternating blocks beginning with $\exists$ & $\Sigma^1_n$ \\
$n$ alternating blocks beginning with $\forall$ & $\Pi^1_n$ \\
Arbitrary & Second-order \\
\bottomrule
\end{tabular}
\end{center}
\end{cor}

\begin{proof}
The first row follows from the discussion after
Proposition~\ref{prop:fot-prefix}. By
Theorem~\ref{thm:two-prefixes} and the observation above,
arbitrary prefixes give us all of Team Logic on nonempty
teams. The last row now follows from Section~\ref{sec:so-lower}.

For the two middle rows, let $\bar u$ be a tuple of
distinct fresh variables and put
\[
  \delta(R,S):=\forall\bar x\bigl(R(\bar x)\leftrightarrow
                    \exists\bar u\,S(\bar x,\bar u)\bigr).
\]
As in the proof of Theorem~\ref{thm:so-lower}, this says
precisely that $S$ represents a team obtained from $X$ by
successively supplementing the variables in $\bar u$.
Thus if $\psi$ translates to $\Psi(S)$ in the enlarged
context, $\exists\bar u\,\psi$ and $\forall\bar u\,\psi$
translate, respectively, to
\[
  \exists S\,(\delta(R,S)\land\Psi(S))
  \qquad\text{and}\qquad
  \forall S\,(\delta(R,S)\to\Psi(S)).
\]
Starting with the first-order translation of the FOT
formula, apply these clauses from the innermost block
outwards. Since $\delta$ is first-order and $\Psi$ occurs
positively in both clauses, its relation quantifiers can
be brought forward without changing their order or kind.

Conversely, in the notation of the proof of
Theorem~\ref{thm:so-lower}, we have
\begin{align*}
  \tau_E(\exists S\,\psi)
    &=\tau_{E\cup\{S\}}(\psi)\lor
      \exists\bar u_S\,\tau_E(\psi),\\
  \tau_E(\forall S\,\psi)
    &=\tau_{E\cup\{S\}}(\psi)\land
      \forall\bar u_S\,\tau_E(\psi).
\end{align*}
In each case the first formula accounts for the empty
relation and the second for all nonempty relations.
For each $E$, consider the context consisting of $\bar x$
and the tuples $\bar u_T$ for bound relation variables
$T\notin E$. Each relation variable denotes a projection
of the team or the empty relation. Thus on nonempty teams
the matrix is expressible in FOT in this context.

By induction, the two translations of $\psi$ have the same
pattern of blocks as its relation prefix. We may insert
vacuous quantifiers, in particular for nullary relations.
Rename bound variables apart. Since the variables in
$\bar u_S$ do not occur free in $\tau_{E\cup\{S\}}(\psi)$,
we may first bring the quantifiers binding them to the
front. We then bring corresponding blocks of the two
prefixes to the front together, using locality as in the
proof of Theorem~\ref{thm:two-prefixes}. This may lengthen
the blocks but introduces no new alternation. Conjunction
and Boolean disjunction correspond to conjunction and
weak disjunction in FOT.

Finally, every $\Pi\,\theta^{\mathrm f}$ holds on the empty
team, since its only supplement is empty and every FOT
formula holds there. Disjoining $\lnot\exists\bar x\,R(\bar x)$
preserves each of the indicated classes, since this disjunct
can be moved past any prefix of relation quantifiers.
\end{proof}

Corollary~\ref{cor:eso-prefix} holds also for QLTP if we
interpret the second column over $\M_{\ft}$ and retain the
condition on the empty team. Indeed, by
Proposition~\ref{prop:fot-embedding}, the truth of
$\theta^{\mathrm f}$ depends only on the pointwise reduct,
and ordinary quantification preserves this property.
By~\eqref{eq:atomic-flattening}, a QLTP formula $\varphi$
is equivalent to $\rho\varphi$ iff any two property structures
with the same pointwise reduct agree on $\varphi$ on every
team. In this case the translation following
Proposition~\ref{prop:so-upper} expresses $\varphi$ in ordinary
second-order logic over $\M_{\ft}$. Thus, by the last row,
$\varphi$ is equivalent to some $\Pi\,\theta^{\mathrm f}$ with
$\theta$ in FOT iff its truth depends only on the pointwise
reduct and it holds on every empty team.

\subsubsection*{Independence Logic}

The $\Sigma^1_1$ case of Corollary~\ref{cor:eso-prefix}
shows that the formulas $\exists\bar u\,\theta^{\mathrm f}$
of Team Logic define precisely the same team properties as
Independence Logic. For domains of size at least two this
follows from Galliani's characterization on nonempty
teams~\cite{galliani2012inclusion}, since both classes of
formulas hold on the empty team.

On a one-element domain $R$ is full whenever $X$ is nonempty,
and each quantified relation is either empty or full.
Considering these two possibilities reduces the existential
second-order formula to a first-order sentence. Combine this
sentence and the Independence Logic formula for larger
domains by split disjunction, conjoining to each the
corresponding first-order condition on the size of the
domain. The disjunct with the false condition must receive
the empty team. The usual translation of Independence Logic
into existential second-order logic works for every nonempty
domain.

\subsubsection*{A reduction to first-order provability}

Let $\Gamma$ consist of formulas $\gamma=\exists\bar u_\gamma\,\alpha_\gamma$
and let $\varphi=\forall\bar w\,\beta$. Either block may be
empty. We allow as matrices both formulas in constant prefix
form and translations of FOT formulas.

With $R$ naming the team in a common finite context, the
proofs of Proposition~\ref{prop:fot-prefix} and
Corollary~\ref{cor:eso-prefix} give effective translations
$\exists S_\gamma\,\chi_\gamma(R,S_\gamma)$ and $\forall T\,\chi(R,T)$
with first-order matrices, valid also on the empty team.
Since the witnesses for the $S_\gamma$ can be chosen
independently and $T$ is arbitrary, first-order completeness
gives
\[
  \Gamma\models_{\mathrm{TL}}\varphi
  \iff
  \{\chi_\gamma(R,S_\gamma):\gamma\in\Gamma\}
  \vdash_{\mathrm{FO}}\chi(R,T),
\]
where the $S_\gamma$ and $T$ are distinct fresh relation
symbols. In particular, finitely many premises suffice.
For sentence consequence take the empty context and add
$R()$ to the first-order premises. For related axiomatizations
see~\cite{Kontinen2013,Hannula2015,Yang2019Negation}.

By~\eqref{eq:tl-flat}, the reduction applies also in QLTP
after flattening the predicate atoms. If the truth of the
formulas depends only on the pointwise reduct, QLTP and
Team Logic already agree on consequence. For FOT consequences
of Independence Logic formulas we may use the same argument,
translating the premises into existential second-order logic
and the conclusion into first-order logic.

For interpolation, suppose $\gamma\models_{\mathrm{TL}}\varphi$
on teams, with $\gamma$ and $\varphi$ as above. Then $\varphi$
holds on every empty team iff there is an FOT formula $\xi$
using only the common nonlogical symbols and free variables
such that
\[
  \gamma\models_{\mathrm{TL}}\xi^{\mathrm f}
  \qquad\text{and}\qquad
  \xi^{\mathrm f}\models_{\mathrm{TL}}\varphi.
\]
Every FOT formula holds on the empty team, giving one direction.
Conversely, let $\bar y$ and $\bar z$ enumerate the variables
free only in $\gamma$ and only in $\varphi$, respectively.
By Proposition~\ref{prop:adjoints},
\[
  \exists\bar y\,\gamma
  \models_{\mathrm{TL}}
  \forall\bar z\,\varphi.
\]
Applying the reduction above, with $R$ naming the team
in the context of the common free variables, we obtain
a first-order consequence
\[
  \chi_1(R,S)\models_{\mathrm{FO}}\chi_2(R,T).
\]
By Craig's interpolation theorem there is a first-order
sentence $\eta(R)$ using only $R$ and the common nonlogical
symbols such that
\[
  \chi_1(R,S)\models_{\mathrm{FO}}\eta(R)
  \models_{\mathrm{FO}}\chi_2(R,T).
\]
Since neither $S$ nor $T$ occurs in $\eta(R)$, we may
existentially quantify $S$ and universally quantify $T$.
On nonempty teams express $\eta(R)$ by an FOT formula $\xi$
and apply Proposition~\ref{prop:adjoints} again. On the empty
team both $\xi^{\mathrm f}$ and $\varphi$ hold.

Any property in both middle rows of
Corollary~\ref{cor:eso-prefix} for $n=1$ is therefore defined
by an FOT interpolant between its two definitions. Conversely,
every FOT-definable property belongs to both rows, by adding
vacuous quantifiers.

Since weak negation interchanges these two classes, we
recover Yang's characterization~\cite{Yang2019Negation}:
a formula of Independence Logic admits a weak negation
in Independence Logic iff it is equivalent to an FOT
formula.

\section{Uniform substitution and Team Logic}
\label{sec:substitution-tl}

\subsection{Constancy and uniform substitution}
\label{sec:arbitrary-constancy}

In Section~\ref{sec:team-logic} we recovered the pointwise
interpretation of predicates in two ways, either by imposing
flatness by means of additional premises or by a uniform
substitution. We now show that the same can be done for
constancy.

\subsubsection*{Implicit definability of constancy}

By Section~\ref{sec:constancy}, no constancy-free formula
defines $\con(x)$. We can, however, require a unary predicate
$Q$ to express constancy by means of a constancy-free
sentence. Put
\[
\begin{aligned}
  K_Q:={}&\forall x\bigl(\ft(Q(x))\land(\ibot\subset Q(x))\bigr)\\
         &{}\land\forall x\forall y\bigl((Q(x)\land Q(y))\to
                         ((x=y)\lor(x\neq y))\bigr).
\end{aligned}
\]
Here $\lor$ is Boolean disjunction and $x\neq y$ abbreviates
$\slnot(x=y)$.

\begin{prop}\label{prop:axiom-constancy}
Let $\M=(M,I)$ be a property structure and $X$ a team over $\M$.
If $X$ is nonempty, then
\[
  \M,X\models K_Q
  \iff I(Q)=\{A\subseteq M:|A|\leq 1\}.
\]
On the empty team $K_Q$ holds iff $\emptyset\in I(Q)$.
\end{prop}
\begin{proof}
For nonempty $X$ we may assume by locality that
$X=\{\emptyset\}$. The first conjunct requires every
singleton to belong to $I(Q)$, by Proposition~\ref{prop:pointwise},
and $\ibot\subset Q(x)$ requires $\emptyset\in I(Q)$.

If $A\in I(Q)$ has at least two elements, supplement
first $x$ and then $y$ with the whole of $A$ to obtain
a team $Y$ with $Y(x,y)=A\times A$.
Then $Q(x)\land Q(y)$ holds, but neither $x=y$ nor $x\neq y$
holds. Conversely, if $Q$ expresses constancy, both conjuncts
hold, since two constant values are either equal or distinct.

On the empty team the claim follows from
Lemma~\ref{lem:empty-team}, since $\varepsilon(K_Q)$ is
equivalent to $p_Q$.
\end{proof}

Let $Q$ be fresh. Every property structure has a unique
expansion satisfying $K_Q$ as a sentence. Thus $K_Q$
defines $Q$ implicitly in the sense of Beth~\cite{Beth1953}.
An explicit definition would be a constancy-free formula
in the original signature, with free variables among
$\{x\}$, agreeing with $Q(x)$ on every team in every
such expansion. The example following
Corollary~\ref{cor:constancy-free} rules this out even over
finite structures and even if agreement is required only
on nonempty teams.

For a QLTP formula $\varphi$, let $\varphi^Q$ be obtained by
expanding all abbreviations and replacing each $\con(t)$ by
$Q(t)$. In the unique expansion satisfying $K_Q$, $\varphi^Q$
agrees with $\varphi$ on every team. Hence
\[
  \Gamma\models\varphi
  \iff
  \{K_Q\}\cup\{\gamma^Q:\gamma\in\Gamma\}\models\varphi^Q.
\]
This holds for both notions of consequence. Indeed, if
$K_Q$ holds on the empty team, then $\emptyset\in I(Q)$,
so $\varphi^Q$ and $\varphi$ agree there by
Lemma~\ref{lem:empty-team}.

Taking the original signature to be empty, we obtain from
Corollary~\ref{cor:concrete-incompleteness} that constancy-free
sentence consequence is noncompact already in the signature
$\{Q\}$. Validity in this fragment is not recursively enumerable
either, since $K_Q\to\sigma^Q$ is valid iff $\sigma$ is,
and the translation is effective.

For a predicate $P$ of arity $k\geq 1$, replace $Q$ in $K_Q$
by $P$ and $x,y$ by disjoint $k$-tuples of distinct variables,
using tuple equality and its subteam negation. The same proof
gives $I(P)=\{A\subseteq M^k:|A|\leq 1\}$, so $P(t,\ldots,t)$
expresses $\con(t)$.

\subsubsection*{Closure under uniform substitution}

In Team Logic the formulas in constant prefix form define
precisely the elementary properties of nonempty teams, by
Proposition~\ref{prop:fot-prefix}. We now close this class
of formulas under uniform substitution in QLTP.

\begin{thm}\label{thm:substitution-closure}
Every QLTP formula $\varphi$ in $\La$ is equivalent, on
all teams in all property structures, to a formula obtained
by a single uniform substitution of one formula in constant
prefix form into another.

Moreover, we may substitute a fixed formula $\eta(x)$
in the empty signature for a fresh unary predicate $Q$
in a constancy-free formula of $\La\cup\{Q\}$ valid in
Team Logic. The free variables of $\varphi$ are unchanged.
\end{thm}
\begin{proof}
Let $Q$ be a fresh unary predicate. Instead of adding
the premise $K_Q$, we may substitute
$\delta(x):=\exists^1y\,(y=x)$ for $Q(x)$.
Both $\delta(x)$ and $\varphi^Q$ are in constant prefix
form, the latter with an empty prefix. Since $\delta(x)$
expresses constancy, $[\delta/Q]$ interprets $Q$ as in
the unique expansion of $\M$ satisfying $K_Q$.
Thus~\eqref{eq:substitution} gives
\[
  \M,X\models\varphi
  \iff
  \M,X\models\varphi^Q[\delta/Q].
\]

For the second assertion, put $\eta(x):=\forall^1y\,\lnot(y=x)$.
This formula is in constant prefix form and is equivalent
to $\lnot\con(x)$. Let $\psi$ be obtained
from $\varphi$ by expanding all abbreviations and
replacing each $\con(t)$ by $\lnot Q(t)$.
Then $\Flat(Q)\lor\psi$ is constancy-free and valid
in Team Logic.

Since $\eta(x)$ fails on the empty team, substituting
$\eta$ for $Q$ makes $\Flat(Q)$ false on every team,
by Section~\ref{sec:team-logic}. Moreover, $\lnot Q(t)$
now expresses $\con(t)$. Hence
\[
  \M,X\models\varphi
  \iff
  \M,X\models(\Flat(Q)\lor\psi)[\eta/Q].\qedhere
\]
\end{proof}

The first substitution illustrates why we specified the
presentation of Team Logic in Section~\ref{sec:team-logic}.
In Team Logic $Q(x)$ and $\ft(Q(x))$ are equivalent.
Substituting $\delta$ for $Q$ gives, up to equivalence,
$\con(x)$ and $\ft(\con(x))$, respectively. The latter holds
on every team, since $x$ is constant on every singleton.
In QLTP the original formulas already differ if we interpret
$Q$ by the property of constancy and take a team on which
$x$ assumes at least two distinct values.

\subsection{The schematic fragment of Team Logic}
\label{sec:schematic}

As we have just seen, every QLTP formula is equivalent to a
substitution instance of a formula valid in Team Logic.
We now turn to those consequences of Team Logic that are
preserved under every uniform substitution.

Adapting the definition of the \emph{schematic fragment}
in \cite{NakovQuadrellaro2026} to the
presentation of Team Logic in Section~\ref{sec:team-logic},
we put
\[
  \Gamma\models_{\mathrm s}\varphi
  \iff
  \sigma(\Gamma)\models_{\mathrm{TL}}\sigma(\varphi)
  \text{ for every substitution }\sigma.
\]
As in Proposition~\ref{prop:substitution}, we allow fresh
predicate symbols in a common extension of the signature.
Arbitrarily many predicates may be replaced simultaneously,
each by a finite formula. We consider both sentence consequence
and consequence on teams in a common finite context, allowing
arbitrary sets of premises.%
\footnote{For infinitely many premises it matters that we
allow simultaneous substitution for infinitely many predicates.
For distinct unary $P_i$, the premises
$\{\lnot\Flat(P_i):i<\omega\}$ hold in a one-element property
structure with $I(P_i)=\emptyset$ for every $i$. Replacing
only finitely many $P_i$ always leaves a set of premises
inconsistent in Team Logic.}

Since substitutions compose, $\models_{\mathrm s}$ is the
largest consequence relation contained in $\models_{\mathrm{TL}}$
that is closed under uniform substitution.

By Proposition~\ref{prop:substitution} and the identity
substitution we have
\[
  \Gamma\models\varphi
  \quad\Longrightarrow\quad
  \Gamma\models_{\mathrm s}\varphi
  \quad\Longrightarrow\quad
  \Gamma\models_{\mathrm{TL}}\varphi.
\]
The converse of the second implication fails even on
one-element domains. Indeed, $\Flat(P)$ is valid in Team
Logic, whereas substituting $\bot$ for $P(x)$ makes it
false on every team, since $\bot$ fails on the empty team.

To investigate the converse of the first implication,
observe that by~\eqref{eq:substitution},
\[
  \mathcal N,X\models_{\mathrm{TL}}\sigma(\varphi)
  \iff
  (\mathcal N_{\P})_\sigma,X\models\varphi.
\]
We therefore need to determine which property structures
are of the form $(\mathcal N_{\P})_\sigma$.

For a fixed domain $M$, let $\mathcal F_k(M)$ consist of
the families of $k$-ary relations on $M$ definable in ordinary
second-order logic with finitely many relation parameters
on $M$. The definition and the parameters may depend on
both the family and $M$.

\begin{lemma}\label{lem:schematic}
Schematic consequence in Team Logic is QLTP consequence
restricted to the property structures $\M=(M,I)$ such that
$I(P)\in\mathcal F_k(M)$ for every $k$-ary predicate $P$.
It suffices to substitute formulas in two-block normal form
in which $\ilor$ does not occur even after expanding
abbreviations.
\end{lemma}
\begin{proof}
By Proposition~\ref{prop:so-upper} and the observation
following it, the Team Logic formula $\psi_P$ substituted
for $P$ gives an ordinary second-order definition of
$I_\sigma(P)$ in $(\mathcal N_{\P})_\sigma$. The interpretations
of the finitely many predicates occurring in $\psi_P$ serve
as parameters. Individual constants may be represented by
singletons.

Conversely, fix $\M$ as in the statement. Give all the
relation parameters fresh names in a single ordinary
structure $\mathcal N$ with domain $M$ and the same
individual constants as $\M$. Interpret the original
predicates arbitrarily. By Section~\ref{sec:so-lower} we
obtain for each $P$ a Team Logic formula $\eta_P$ defining
$I(P)$ on nonempty teams in context $\bar x_P$. Put
\[
  \psi_P:=
  \begin{cases}
    \ibot\lor\eta_P & \text{if }\emptyset\in I(P),\\
    \lnot\ibot\land\eta_P & \text{otherwise}.
  \end{cases}
\]
Since $\M$ is fixed, we may make this choice for each $P$.
The resulting substitution satisfies
$(\mathcal N_{\P})_\sigma=\M$.

Finally, apply Theorem~\ref{thm:two-prefixes} to each $\psi_P$.
As in the proof of Corollary~\ref{cor:possibility}, replace
each $\uparrow(\ibot\land Q(z,\ldots,z))$ by $\top$.
Expand $\mathcal N$ by fresh $2k$-ary predicates $E_k$
interpreted by tuple disequality. We may then replace
\[
  \Diamond(\bar v=\bar t)
  \quad\text{by}\quad
  \lnot E_k(\bar v,\bar t),
\]
where the tuples have length $k$. Both formulas say that
some assignment in the team gives the two tuples the same
value. Thus the new substitution gives the same $\M$.
This uses the freedom to choose the interpretations of
the fresh predicates $E_k$.
\end{proof}

\begin{thm}\label{thm:schematic}
Over finite structures the schematic fragment of Team Logic
coincides with QLTP, both for sentence consequence and for
consequence on teams. It suffices to substitute Boolean
combinations of predicate atoms, allowing fresh predicates.

Over arbitrary structures the schematic fragment strictly
contains QLTP for both notions of consequence. There is
a sentence with a single unary predicate which has a QLTP
countermodel of every infinite cardinality, although all
its substitution instances hold on every team in Team Logic.
\end{thm}
\begin{proof}
\emph{Finite structures.}
Let $\M=(M,I)$ be finite and take an ordinary structure
$\mathcal N$ with the same domain and constants.
For each arity $k$ occurring in $\La$ and each $\bar a\in M^k$,
interpret a fresh $k$-ary predicate $Q^k_{\bar a}$ by
$M^k\setminus\{\bar a\}$. Then
\[
  \mathcal N,X\models_{\mathrm{TL}}\lnot Q^k_{\bar a}(\bar x)
  \iff \bar a\in X(\bar x).
\]
Since $M^k$ is finite, we can specify $X(\bar x)$ by saying
which tuples occur and which do not. For each $k$-ary $P$,
take the Boolean disjunction of these descriptions over
the relations in $I(P)$, using a contradiction if $I(P)$
is empty. This works also for nullary predicates and the
empty team. Thus a single substitution gives
$(\mathcal N_{\P})_\sigma=\M$, as required.

\emph{Arbitrary structures.}
Let $\La=\{P\}$ with $P$ unary. We construct an
$\La_{\mathrm{SO}}$-sentence $\Theta$ with models of every
infinite cardinality such that $I(P)\notin\mathcal F_1(M)$
in every model of $\Theta$. The separating sentence will be
$\ibot\lor\lnot\Theta^{\mathrm t}$. The idea is to require
$I(P)$ to enumerate a collection containing $\mathcal F_1(M)$
and then diagonalize against this enumeration.

Given distinct elements $0,1\in M$ and a bijection
$j\colon M^2\to M$, put, for~\mbox{$A,X\subseteq M$},
\[
  A\oplus X=\{j(0,a):a\in A\}\cup\{j(1,x):x\in X\},
  \qquad
  U(A,X):=\widehat P(A\oplus X).
\]
For a binary relation $H$ put $H_a=\{b:H(a,b)\}$.
We use these as abbreviations in $\La_{\mathrm{SO}}$. For
instance, $\widehat P(A\oplus X)$ abbreviates
$\exists Z\,(Z=A\oplus X\land\widehat P(Z))$, where equality
is expressed by the corresponding condition on membership.

Put $p(j(a,b))=a$ and write
\[
  U_A=\{X\subseteq M:U(A,X)\},
  \qquad
  \mathcal C=\{U_A:A\subseteq M\}.
\]
Let $\Theta$ assert that there are such $0,1,j$ for which
\[
  \{X\subseteq M:\exists a\in M\,(X\subseteq H_a)\}
  \in\mathcal C
\]
for every binary relation $H$, and $\mathcal C$ is closed
under complementation, binary intersections and the operation
\[
  \mathcal A\longmapsto\{p[Y]:Y\in\mathcal A\}.
\]
All these conditions can be expressed in $\La_{\mathrm{SO}}$.
We quantify over the ternary graph of $j$, and membership
in $\mathcal C$ is expressed by existential quantification
over a unary relation. Thus the first condition is
\[
  \forall H\exists A\forall X\bigl(
    U(A,X)\leftrightarrow
    \exists a\forall b\,(X(b)\to H(a,b))\bigr),
\]
and the last condition is
\[
  \forall A\exists B\forall X\bigl(U(B,X)\leftrightarrow
  \exists Y\bigl(U(A,Y)\land
  \forall a\,(X(a)\leftrightarrow\exists b\,Y(j(a,b)))\bigr)\bigr).
\]

We claim that $\mathcal F_1(M)$ is the least collection
satisfying these four conditions for fixed $0,1,j$.
It satisfies them since $H$ and the graph of $j$ may
themselves be used as relation parameters.
For the last condition, use the right-hand side of the
displayed equivalence with $U(A,Y)$ replaced by a definition
of $\mathcal A$.

Conversely, suppose that $\mathcal C$ satisfies these
conditions. By the proof of Lemma~\ref{lem:schematic},
each member of $\mathcal F_1(M)$ is defined on all teams
in context $x$ by a Team Logic formula without $\ilor$
in some ordinary structure $\mathcal N$ with domain $M$.
We show that the four conditions suffice to interpret all
such formulas.

Choose all bound variables fresh and retain $x$ throughout.
In each successive context $\bar v$ we identify assignments
with elements of $M$ by the bijections
\[
  e_x(s)=s(x),\qquad
  e_{\bar v,y}(s[a/y])=j(e_{\bar v}(s),a).
\]
By induction on $\varphi$ we show that
\[
  \{e_{\bar v}[X]:\mathcal N,X\models_{\mathrm{TL}}\varphi\}
  \in\mathcal C,
\]
where $X$ ranges over teams in context $\bar v$.

For equality, predicate atoms and $\ibot$, the condition
is that $e_{\bar v}[X]$ be contained in a fixed subset of
$M$. Take all $H_a$ equal to this subset. For $\con(t)$
take $H_a=\{e_{\bar v}(s):t^s=a\}$. Thus the first
condition gives all the atoms.

The next two conditions give negation and conjunction.
For $\exists y$, observe that
\[
  p[e_{\bar v,y}[Y]]=e_{\bar v}[X]
  \iff \pi_y(Y)=X.
\]
By Section~\ref{sec:universal-adjunctions}, these $Y$ are
precisely the supplements of $X$ at $y$. Thus the last
condition gives existential quantification. Taking $\bar v=x$
proves the claim.

Now fix any infinite $M$ and choose $0,1,j$ as above.
There are at most $2^{|M|}$ members of $\mathcal F_1(M)$,
since up to renaming there are only countably many formulas
and at most $2^{|M|}$ choices of the parameters for each.
Enumerate these families as $(\mathcal B_A)_{A\subseteq M}$,
allowing repetitions, and put
\[
  I(P)=\{A\oplus X:A\subseteq M,\ X\in\mathcal B_A\}.
\]
Since $A\oplus X$ determines both $A$ and $X$, we have
$U_A=\mathcal B_A$. Thus $\mathcal C=\mathcal F_1(M)$,
giving a model of $\Theta$.

Finally, fix any model of $\Theta$ and witnesses $0,1,j$.

If $I(P)\in\mathcal F_1(M)$, then also
\[
  \mathcal D=\{X\subseteq M:\lnot U(X,X)\}\in\mathcal F_1(M),
\]
since we may apply the definition of $I(P)$ to $X\oplus X$,
using the graph of $j$ and the singletons $\{0\},\{1\}$ as
additional relation parameters. By the claim,
$\mathcal F_1(M)\subseteq\mathcal C$, so $\mathcal D=U_A$
for some $A\subseteq M$. But then
\[
  A\in U_A\iff A\notin U_A,
\]
a contradiction.

Thus, by Lemma~\ref{lem:schematic} and Theorem~\ref{thm:so-lower},
every substitution instance of $\ibot\lor\lnot\Theta^{\mathrm t}$
holds on every nonempty team in Team Logic. The disjunct
$\ibot$ ensures truth on the empty team. Each model of
$\Theta$ is a QLTP countermodel to this sentence.
\end{proof}

Thus, for a fixed signature, schematic consequence over
arbitrary structures coincides with QLTP consequence iff
all predicates are nullary. Indeed, every family of nullary
relations is definable without parameters. For a $k$-ary
predicate $Q$ with $k\geq 1$, substitute $Q(x,\ldots,x)$
for $P(x)$ in the separating sentence, taking $P$ fresh.
Schematic validity is preserved by substitution, and from
any QLTP countermodel we obtain one for the new sentence
by putting
\[
  I(Q)=\{\{\langle a,\ldots,a\rangle:a\in A\}:A\in I(P)\}.
\]

The use of fresh predicates is essential in general, even
over finite structures. In the signature consisting of one
unary predicate $P$, let $\Xi$ say that $M=\{a,b,c\}$ for
some distinct $a,b,c$ and $I(P)=\{\{a\},\{a,b\}\}$. This
is expressible in $\La_{\mathrm{SO}}$. The two sets determine
$a,b,c$ uniquely. Yet every ordinary three-element structure
in this signature has a nonidentity automorphism, which
preserves every family definable in it in Team Logic. Thus
$\ibot\lor\lnot\Xi^{\mathrm t}$ has a finite QLTP countermodel,
although all substitution instances in the original signature
hold on every team in Team Logic.

\section{Conclusion and further work}

Allowing predicates to denote arbitrary families of relations
gives a logic closed under uniform substitution. We recover
Team Logic by requiring these families to be flat. If fresh
predicates are allowed, the schematic fragment of Team Logic
coincides with QLTP over finite structures. Over arbitrary
structures the inclusion is strict iff the signature contains
a predicate of positive arity
(Theorem~\ref{thm:schematic} and the observation following
its proof).

A natural continuation of the present work is to develop
a counterpart of Dependence Logic that is closed under
uniform substitution. By Corollary~\ref{cor:eso-prefix},
the formulas $\exists\bar u\,\theta^{\mathrm f}$ with $\theta$
in FOT have in Team Logic the expressive power of existential
second-order logic on nonempty teams. This class fails to be
closed under uniform substitution even up to sentence equivalence.

Indeed, let $\chi$ be such a sentence in the empty signature
expressing infinitude. Let $\alpha(P)$ say that the unary
predicate $P$ is empty, for example
$(\dot\sim\exists^1x\,P(x))^{\mathrm f}$. Since $\chi$ holds on
the empty team, it follows by locality that in context $x$
it defines $\P(M)$ if $M$ is infinite and $\{\emptyset\}$
if $M$ is finite. Thus, by~\eqref{eq:substitution},
$\alpha[\chi/P]$ expresses finiteness, which by first-order
compactness is not definable in existential second-order logic.

Omit contradictory negation from the grammar of Section~2
and take pointwise inequality, Boolean disjunction, full team
expansion $\dup$ and $\forall^1$ as primitives. The resulting
\emph{positive fragment} is closed under uniform substitution
of positive formulas. Both Proposition~\ref{prop:substitution}
and the definition of $\exists^1$ still apply. For a tuple
$\bar u$ of distinct fresh variables,
\[
\begin{aligned}
  \dep(\bar x,y)
    &\quad\text{is equivalent to}\quad
      \forall^1\bar u\,(\bar x\neq\bar u\ilor\con(y)),\\
  \ft(P(\bar x))
    &\quad\text{is equivalent to}\quad
      \forall^1\bar u\,(\bar x\neq\bar u\lor P(\bar u)).
\end{aligned}
\]
Here $\bar x\neq\bar u$ is the split disjunction of the
inequalities $x_i\neq u_i$, with $\ibot$ for the empty tuple.
For the first equivalence, due to Galliani, see
\cite[Lemma~5.16(d)]{Hella2023}. In the second, $P(\bar u)$
is required precisely when the chosen tuple occurs in
$X(\bar x)$.

In the empty signature the positive fragment coincides, up to
definitions, with Kontinen and Yang's $\mathrm D\oplus\mathrm{FOT}^{\downarrow}$.
Indeed, put first-order formulas in negation normal form
and observe that constancy is a special case of dependence
and $\ibot$ is expressed by $\exists z\,(z\neq z)$. Thus,
by \cite[Theorem~5.1]{KontinenYang2023Elementary}, we obtain
the expressive power of Dependence Logic also for open
formulas. Since in the empty signature every formula of
this fragment holds on the empty team, the two disjunctions
agree on one-element domains. There the constant quantifiers
also coincide with the ordinary ones, so we may combine the
cases as in Section~\ref{sec:lift-prefix}.
For sentences we obtain existential second-order
logic~\cite{Vaeaenaenen2007}.

Every positive formula is monotone in the interpretations
of the predicates. Thus $\slnot\ft(P(\bar x))$ is not
expressible in this fragment. It remains to characterize
the team properties definable in the positive fragment
over arbitrary property structures.

The possibility of extending the construction of LTP to
the first-order setting was raised in the conclusion of
\cite{EngstromLorimer2023}. QLTP gives one such extension
at the semantic level. For each context $V$ we have the
algebra of team properties $\P(B)$, where $B=\P(M^V)$.
In LTP the Boolean algebra $B$ may be arbitrary. As $M$
and $V$ vary, the algebras $B$ obtained here are, up to
isomorphism, precisely the nontrivial complete atomic
Boolean algebras. This is reflected in the description of
flattening in Proposition~\ref{prop:pointwise}. The atoms
of $B$ are the singleton teams, and $\ft(A)$ is the
principal ideal generated by the join of the atoms
belonging to $A$.

To relate the different contexts we use weakening, which
preserves the operations common to LTP and QLTP and, by
Proposition~\ref{prop:adjoints}, determines both quantifiers.

A further problem is to characterize the systems of Boolean
algebras that admit embeddings into such a system over a
common domain $M$, preserving the empty-team constant,
split disjunction, weakening and both quantifiers.

\section*{Funding}

This work was supported by the Swedish Research
Council (Vetenskapsr{\aa}det) [grant number 2022-01685].

\section*{Acknowledgements}

OpenAI's Codex, using the models GPT-6.2-Astra and GPT-6.3-Astra, was used to
explore mathematical questions, search the literature, develop and check
proofs, and draft and revise parts of this paper. In particular,
GPT-6.3-Astra contributed to the formulation and proofs of the normal form
theorem (Theorem~\ref{thm:two-prefixes}) and the result on the schematic
fragment of Team Logic (Theorem~\ref{thm:schematic}). The author directed the
use of these tools, critically assessed their suggestions, verified the
mathematical arguments and references, and takes full responsibility for the
final manuscript.

\section*{Conflict of interest}

The author has no conflicts of interest to declare.

\bibliographystyle{alpha}
\bibliography{refs}

\end{document}